\documentclass[reqno]{amsart}

\usepackage[english]{babel}
\usepackage[centering]{geometry}

\usepackage{amsmath,amssymb,amsfonts,amsthm,amscd}
\usepackage{mathrsfs}
\usepackage{amsbsy,bm}
\usepackage{enumerate}
\usepackage{textcomp}
\usepackage{xcolor}
\usepackage{caption}
\usepackage{subcaption}
\usepackage{booktabs}
\usepackage{graphicx}
\usepackage{needspace}

\usepackage{hyperref}

\hypersetup{
  hidelinks
}

\numberwithin{equation}{section}

\makeatletter
\def\subsection{\@startsection{subsection}{2}%
  \z@{.5\linespacing\@plus.7\linespacing}{.3\linespacing}%
  {\normalfont\bfseries}}
\makeatother

\renewcommand{\epsilon}{\varepsilon}

\newtheorem{theorem}{Theorem}[section]
\newtheorem*{theorem*}{Theorem}
\newtheorem{lemma}[theorem]{Lemma}

\theoremstyle{definition}

\newtheorem{Example}{Example}[section]

\title[Weighted Anisotropic Inverse Curvature Flow]
{Anisotropic-Length-Preserving Weighted Anisotropic Inverse Curvature Flow}
\author{Zhishuai Liu, Guoxin Wei}
\address{School of Mathematical Sciences, South China Normal University,
	Guangzhou 510631, People's Republic of China}
\date{}

\email{liuzs@m.scnu.edu.cn}
\email{weiguoxin@tsinghua.org.cn}

\makeatletter
\@namedef{subjclassname@2020}{\textup{2020} Mathematics Subject Classification}
\makeatother



\begin{document}

\begin{abstract}
In this paper, we study the anisotropic-length-preserving weighted anisotropic inverse curvature flow for smooth convex closed plane curves.
Assuming the global existence of solutions, we establish that the curvature of embedded convex closed curves evolving under this flow converges smoothly to that of the boundary of a suitably rescaled Wulff shape, where the scaling factor is determined by the initial anisotropic length.
Furthermore, we establish a sufficient condition for the global existence of the flow and construct an example of finite time curvature blow-up.
\end{abstract}

\maketitle

\section{Introduction}

\subsection{Background}
In the past few decades, the plane curve flows have received a lot of attention.
A plane curve flow is a one-parameter family of closed plane curves $\gamma(\cdot,t)$, defined for $t\in[0,T)$ for some $T>0$.
The curves evolve in the direction of their inward unit normal vector field $\mathbf{n}$ with normal speed $V$, namely,
\begin{equation}\label{1.1}
  \left\{
  \begin{array}{ll}
  \dfrac{\partial \gamma}{\partial t}(\cdot,t)=V(x,\kappa,\theta)\mathbf{n},
  & \text{in } S^1\times(0,T),
  \\[2mm]
  \gamma(\cdot,0)=\gamma_0(\cdot),
  & \text{on } S^1,
  \end{array}
  \right.
\end{equation}
where $\gamma_0:S^1\to\mathbb{R}^2$ is a given smooth closed curve.
The normal speed $V$ is assumed to depend on the curvature $\kappa$, the tangent angle $\theta$, and the position vector $x=\gamma(\cdot,t)$.
When the velocity $V$ is taken to be signed curvature $\kappa$ of evolving curves, the curvature flow \eqref{1.1} is the famous curve shortening flow.
This flow was proposed by Mullins~\cite{24} in 1956 to describe the motion of an antiphase grain boundary in annealing metals.
Gage and Hamilton~\cite{9} showed that any embedded closed convex initial curve shrinks to a point in finite time and becomes asymptotically circular after suitable rescaling.
Later, Grayson~\cite{17} extended this result to arbitrary embedded closed initial curves.
As a natural generalization of the curve shortening flow, expanding flows driven by negative powers of the curvature have also been extensively studied.
Urbas \cite{33} studied immersed closed convex plane curves evolving by the inverse curvature flow with normal speed $V=-\kappa^{-p}$, where $0<p\leq 1$, and proved that the flow exists for all time.

Since anisotropy is indispensable in dealing with crystalline materials, Mullin's theory could be generalized to the anisotropic case.
Gage~\cite{8} and Gage--Li~\cite{10} considered the anisotropic version of curve shortening flow for any sequence of rescaled times tending to infinity, where the inner normal velocity is $V=\psi(\theta)\kappa$ and $\psi$ is a $2\pi$-periodic smooth positive function of the tangential angle $\theta$.
They obtained that for any sequence of rescaled times tending to infinity, the rescaled flow converges to a limiting shape along some subsequence of time, and the limiting shapes are such that their motion under the flow is simply homothetically shrinking.
Andrews \cite{1} gave a systematic study on the anisotropic flows for embedded closed convex curves with inner normal velocity $V = \alpha\psi(\theta)\kappa^{\alpha}$ ($\alpha \neq 0$), and showed that the evolution behaviour of flow depends crucially on the value of $\alpha$. For $\alpha<0$, he showed that any embedded convex curve expands to infinity in finite time if $\alpha<-1$, and in infinite time if $-1 \leq\alpha < 0$.
In both cases, after rescaling about the origin to keep their enclosed area constant,
the evolving curves converge to a limiting shape, and the limiting shape is the unique closed  convex curve $($up to scaling$)$ for which the motion under the flow is simply homothetically expanding about the origin.
For the study of the evolution of immersed closed convex curves under the flow $V=\alpha\psi(\theta)\kappa^{\alpha}$, we refer the reader to Wang--Wang \cite{35}.

On the other hand, people are interested in the curvature flow with some geometric constraint.
If the length constraint is proposed, Ma and Zhu \cite{22} considered a length-preserving
curvature flow with
\begin{equation*}
  V=\kappa-\frac{\int_{\gamma}\kappa^2 ds}{2\pi}.
\end{equation*}
People also considered the constrained version for inverse curvature flows. Ma and Cheng \cite{21} studied the area-preserving flow
\begin{equation*}
  V = -\kappa^{-1}+ \frac{1}{L(t)} \int_{\gamma}\frac{ds}{\kappa},
\end{equation*}
where $L(t)$ is the length of evolving curves $\gamma(\cdot,t)$ and $ds$ is the arc-length element.

In \cite{20}, Liu and Wang studied the anisotropic-length-preserving case of the anisotropic inverse curvature flow
\begin{equation}\label{LW}
  \frac{\partial \gamma}{\partial t}
  =\left(-\kappa_{\sigma}^{-\alpha}
  +\frac{\int_{\gamma}\kappa_{\sigma}^{-\alpha+1}\,ds}
  {\int_{\gamma}\kappa_{\sigma}ds}\right)\mathbf{n},
\end{equation}
where $\gamma(\cdot,0)=\gamma_0$ is a smooth, embedded, convex and closed curve.
They proved that if the maximal existence time is finite, then the curvature necessarily blows up.
For any global solution, the anisotropic curvature converges to a positive constant, and the evolving curves asymptotically approach the boundary of a suitably rescaled Wulff shape.
We apply the method of \cite{31} to the study of curvature blow-up.
Further examples of curvature blow-up are given in \cite{13,14}.

Anisotropic curvature flows have been extensively studied.
For the plane case, we refer the reader to Liu--Tsai--Wang~\cite{19}, Liu--Wang~\cite{20}, Pan--Yang~\cite{26} and Sun~\cite{27*}.
For the higher-dimensional case, we refer the reader to Andrews--Lei--Wei--Xiong~\cite{3}, Gao--Wei--Zhou~\cite{11,12} and Wei--Xiong~\cite{37}.
\subsection{Definitions and notation}

Let $\gamma$ be an embedded, smooth, convex, and closed plane curve, where embeddedness means that the curve has no self-intersection.
Let $s$ denote the arc-length parameter of $\gamma$, and set $\mathbf t=\gamma_s$. We choose the orientation of $\gamma$ such that $\mathbf n=R_{\frac{\pi}{2}}\mathbf t$, where
$R_{\frac{\pi}{2}}$ denotes the counterclockwise rotation in $\mathbb R^2$ through the angle $\frac{\pi}{2}$.
The inward unit normal vector $\mathbf n$ and the curvature $\kappa$ are given by
$\mathbf{n}=\frac{\gamma_{ss}}{\|\gamma_{ss}\|}, \kappa=\|\gamma_{ss}\|$.
Throughout this paper, by convexity we mean that $\kappa>0$ everywhere on $\gamma$.

When $\gamma$ is convex, it can be parametrized by its tangent angle
$\theta\in S^1:=\mathbb R/2\pi\mathbb Z$.
The relation among the arc-length parameter $s$, the tangent angle $\theta$ and the curvature $\kappa$ is given by
\begin{equation*}
  \kappa ds=d\theta
\end{equation*}
Define the support function of $\gamma$ with respect to the origin $O$ by
\begin{equation*}
  h(\theta)=-\langle\gamma,\mathbf{n}\rangle.
\end{equation*}
The curvature and the support function are related by
\begin{equation*}
  \kappa(\theta)=\frac{1}{h(\theta)+h''(\theta)}.
\end{equation*}

By Proposition~2.1 of Chou--Zhu~\cite{4}, any smooth $2\pi$-periodic function $h(\theta)$ satisfying  $h''+h>0$ determines a smooth, embedded, closed, convex plane curve by
$\gamma(\theta)= \bigl(h(\theta)\sin\theta+h'(\theta)\cos\theta, -h(\theta)\cos\theta
+h'(\theta)\sin\theta\bigr)$.
Moreover, two curves determined by $h$ and $\widetilde{h}$ differ by a translation if and only if $h-\widetilde{h}=C_1\cos\theta+C_2\sin\theta$ for some constants $C_1$ and $C_2$.

The Euclidean length $L$ of $\gamma$ is given by
\begin{equation*}
  L =\int_{\gamma}ds
  =\int_0^{2\pi}\frac{1}{\kappa}d\theta
  = \int_0^{2\pi}hd\theta,
\end{equation*}
while the enclosed area $A$ is given by
\begin{equation*}
  A =\frac{1}{2}\int_{\gamma}\langle\gamma,-\mathbf{n}\rangle ds
  =\frac{1}{2}\int_{\gamma}h\,ds
  =\frac{1}{2}\int_0^{2\pi}\left(h^2-(h')^2\right)d\theta.
\end{equation*}

Let $\sigma$ be a given positive smooth function satisfying
\begin{equation}\label{1.5}
   \sigma(\theta+2\pi)=\sigma(\theta),
   \qquad
  \sigma''(\theta)+\sigma(\theta)>0,
  \qquad
  \theta\in S^1.
\end{equation}
Set $\varphi(\theta)=\sigma''(\theta)+\sigma(\theta)$.
By \eqref{1.5}, $\varphi>0$ on $S^1$. We denote
\begin{equation*}
  \Lambda_0=\min_{\theta\in S^1}\varphi(\theta),
  \quad
  \Lambda_1=\max_{\theta\in S^1}\varphi(\theta),
\end{equation*}
so that
$0<\Lambda_0\leq\varphi(\theta)\leq\Lambda_1$ for all $\theta\in S^1$.
The anisotropic curvature of $\gamma$ associated with $\sigma(\theta)$ is defined by
\begin{equation}\label{1.6}
  \kappa_{\sigma}(\theta)
  =\varphi(\theta)\kappa(\theta)
  =\bigl(\sigma''(\theta)+\sigma(\theta)\bigr)\kappa(\theta),
\end{equation}
and the anisotropic length is defined by
\begin{equation*}
  L_{\sigma}
  =\int_{\gamma}\sigma ds
  =\int_0^{2\pi}\frac{\sigma}{\kappa}d\theta.
\end{equation*}
Moreover,
\begin{equation*}
  \int_{\gamma}\kappa_{\sigma}ds
  =\int_{\gamma}(\sigma+\sigma'')\kappa ds
  =\int_0^{2\pi}(\sigma+\sigma'')d\theta
  =\int_0^{2\pi}\sigma d\theta.
\end{equation*}

The definition of the Wulff shape is taken from~\cite{28}. We define the
Wulff shape as the intersection of the half-spaces containing the origin
$O$, which are determined by a family of hyperplanes:
\begin{equation*}
   W_{\sigma}
  =\bigcap_{\theta\in S^1}
  \left\{
  \mathbf{x}\in\mathbb{R}^2:-\mathbf{x}\cdot\mathbf{n}(\theta)
  \leq
  \sigma(\theta)\right\},
\end{equation*}
where $\sigma(\theta)$ is a given function satisfying \eqref{1.5}. If the
boundary of the Wulff shape $W_\sigma$ is smooth, it can be parametrized
as follows:
\begin{equation*}
  \partial W_{\sigma}
  =\left\{\mathbf{x}:\mathbf{x}=-\sigma(\theta)\mathbf{n}+\sigma'(\theta)\mathbf{t},
  \quad
  \theta\in S^1
  \right\},
\end{equation*}
and its support function is $\sigma(\theta)$.
The curvature of $\partial W_{\sigma}$ is given by
$\kappa=(\sigma(\theta)+\sigma''(\theta))^{-1}=\varphi(\theta)^{-1}$, so the anisotropic curvature $\kappa_{\sigma}$ of $\partial W_{\sigma}$ is equal to the constant $1$. Moreover, the area $|W_{\sigma}|$ of the Wulff shape $W_{\sigma}$ satisfies
\begin{equation}\label{1.7}
  |W_{\sigma}|
  =-\frac{1}{2}\int_{\partial W_{\sigma}}\mathbf{x}\cdot\mathbf{n}ds
  =\frac{1}{2}\int_{\partial W_{\sigma}}\sigma ds
  =\frac{1}{2}\int_0^{2\pi}\sigma\varphi d\theta
  =\frac{1}{2}L_\sigma(\partial W_{\sigma}).
\end{equation}
In particular, $|W_1|=\pi$ if $\sigma\equiv1$.

\subsection{Main theorem}

In this paper, we study a weighted anisotropic inverse curvature flow of
convex closed plane curves, with a nonlocal term chosen to preserve the
anisotropic length. This anisotropic-length-preserving (ALP) flow is given by
\begin{equation}\label{1.9}
  \left\{
  \begin{array}{l}
  \displaystyle
  \frac{\partial \gamma}{\partial t}
  =m\left(-\kappa_{\sigma}^{-\alpha}
  +\frac{\int_{\gamma}m\kappa_{\sigma}^{-\alpha+1}ds}
  {\int_{\gamma}m\kappa_{\sigma}ds}\right)\mathbf{n},
  \\[2ex]
  \gamma(\cdot,0)=\gamma_0,
  \end{array}
  \right.
\end{equation}
where $\alpha>0$, $m=m(\theta)$ is a smooth, positive, $2\pi$-periodic function such that
$m+m_{\theta\theta}>0$, $\lambda(t)$ is a nonlocal term and $\mathbf{n}$ stands for the inward unit normal vector.
Suppose the initial curve $\gamma_0$  is smooth, embedded, convex and closed curve.
The case $m=1$ corresponds to \eqref{LW}.

Our main theorem is the following.

\begin{theorem}\label{thm1}
Let $\gamma_0$ be an embedded, convex, smooth, closed plane curve.
For this initial curve, the ALP flow \eqref{1.9} either exists for all time or for a finite time only.
During its evolution, the evolving curves $\gamma(t)$ remain convex, and the anisotropic length $L_\sigma(t)$ is preserved as a constant, while the enclosed area $A(t)$ is non-decreasing in time.
If the life span $T < \infty$, then $\limsup_{t\to T} \max_{S^1} \kappa(\theta,t)=\infty$.
On the other hand, if $T=\infty$, the anisotropic curvature $\kappa_{\sigma}$ converges to $\frac{2|W_{\sigma}|}{L_{\sigma}(0)}$ in the $C^{\infty}$ metric as $t\to\infty$, where $|W_{\sigma}|$ denotes the area of the Wulff shape determined by the anisotropic function $\sigma$.
\end{theorem}

The paper is organized as follows.
In Section 2, we derive the evolution equations under the flow \eqref{1.9} and establish the existence of the flow under the assumption of bounded curvature.
In Section 3, we establish a time-independent upper bound for the curvature radius under the Anisotropic-length-preserving flow. For this purpose, we use gradient estimates when $\alpha \geq 1$, and apply the Moser iteration technique when $0<\alpha<1$.
In Section 4, we prove that for any global solution, the curvature of the evolving curve converges smoothly to the curvature of the boundary of the appropriately scaled Wulff shape.
In Section 5, we give a sufficient condition for the global existence of the initial curve. In Section 6, we provide a construction for the curvature to blow up in finite time when $\alpha=1$.
\section{Preparation}

A  convex curve $\gamma$ can be parametrized by its tangent angle $\theta$.
Thus, for a family of  convex curves $\gamma(\cdot,t)$, the tangent angle may be used as a parameter for $\gamma(\cdot,t)$ at each fixed time $t$.
By introducing a suitable tangential velocity $G\mathbf{t}$, we may reparametrize the evolving curves so that $\theta$ is independent of time.
Accordingly, we consider the reparametrized flow
\begin{equation}\label{2.1}
  \left\{
  \begin{array}{ll}
  \displaystyle
  \dfrac{\partial\gamma}{\partial t}(\cdot,t)
  =V\mathbf{n}+G\mathbf{t},
  & \text{in } S^1\times(0,T),
  \\[2mm]
  \gamma(\cdot,0)=\gamma_0(\cdot),
  & \text{on } S^1.
  \end{array}
  \right.
\end{equation}
Here $V=m(\theta)\left(-\kappa_{\sigma}^{-\alpha}+\lambda(t)\right)$, where the nonlocal term $\lambda(t)$ is specified below for the ALP case.
The tangential velocity $G$ will be chosen so that the tangent angle $\theta$ remains independent of time.
As is well known (see, for example,~\cite{4,7}), the addition of a tangential velocity does not affect the geometric evolution of the curve.
Indeed, the original flow and the reparametrized flow differ only by a time-dependent reparametrization.

Let $g=\|\partial_p\gamma\|$. Following~\cite{4}, we have
\begin{equation}\label{2.2}
  \begin{aligned}
  \frac{\partial g}{\partial t}
  &=\left(-\kappa V+G_s\right)g,
  \\
  \frac{\partial\theta}{\partial t}
  &=V_s+\kappa G,
  \\
  \frac{\partial\kappa}{\partial t}
  &=\left(V\kappa-G_s\right)\kappa+\left(V_s+G\kappa\right)_s.
  \end{aligned}
\end{equation}
Choosing $G=-\frac{V_s}{\kappa}$, we obtain $\frac{\partial\theta}{\partial t}=0$.
Hence, $\theta$ may be regarded as a time-independent parameter along the reparametrized flow.

For the ALP flow, the nonlocal term $\lambda(t)$ is given by
\begin{equation}\label{2.4}
  \lambda(t)
  =\frac{\int_{\gamma}m\kappa_{\sigma}^{-\alpha+1}ds}{\int_{\gamma}m\kappa_{\sigma}ds}
  =\frac{\int_0^{2\pi}m\varphi\kappa_{\sigma}^{-\alpha}d\theta}
  {\int_0^{2\pi}m\varphi d\theta}.
\end{equation}

Using $\theta$ as a time-independent parameter, the reparametrized flow \eqref{2.1} is equivalent to the following evolution problem for the curvature $\kappa(\theta,t)$:
\begin{equation}\label{2.5}
  \left\{
  \begin{array}{ll}
  \displaystyle
  \frac{\partial\kappa}{\partial t}
  =\kappa^2\left[m(-\kappa_{\sigma}^{-\alpha})_{\theta\theta}
  -2m_\theta(\kappa_{\sigma}^{-\alpha})_{\theta}
  +\left(m+m_{\theta\theta}\right)
  \left(-\kappa_{\sigma}^{-\alpha}+\lambda(t)\right)\right],
  & (\theta,t)\in S^1\times(0,T),
  \\[2mm]
  \kappa(\theta,0)=\kappa_0(\theta),
  & \theta\in S^1,
  \end{array}
  \right.
\end{equation}
where $\kappa_0(\theta)>0$ denotes the curvature of the initial curve $\gamma_0$.

Set
\begin{equation*}
  \omega=\kappa_{\sigma}^{-\alpha}.
\end{equation*}
Problem \eqref{2.5} can be  equivalently rewritten as
\begin{equation}\label{2.6}
  \left\{
  \begin{array}{ll}
  \displaystyle
  \frac{\partial\omega}{\partial t}
  =\frac{\alpha}{\varphi}\omega^{1-\frac{1}{\alpha}}
  \left[m\omega_{\theta\theta}+2m_\theta\omega_{\theta}
  +\left(m+m_{\theta\theta}\right)\left(\omega-\lambda(t)\right)\right],
  & (\theta,t)\in S^1\times(0,T),
  \\[2mm]
  \omega(\theta,0)=\omega_0(\theta),
  & \theta\in S^1.
  \end{array}
  \right.
\end{equation}

Before studying the monotonicity of the relevant geometric quantities, we recall several geometric inequalities that will be used below.
For an embedded closed plane curve, the classical isoperimetric inequality states that its Euclidean length $L$ and enclosed area $A$ satisfy
\begin{equation*}
     L^2\geq4\pi A.
\end{equation*}

For the corresponding anisotropic isoperimetric inequality, see Theorem~2.8 in~\cite{8} (see also Theorem~2 and Remark~3 in~\cite{28}).
More precisely, let $\sigma$ be a positive smooth $2\pi$-periodic function satisfying
$\sigma''+\sigma>0$.
Then, for any embedded closed convex curve $\gamma$, its anisotropic length $L_{\sigma}$ and enclosed area $A$ satisfy
\begin{equation}\label{2.7}
  L_{\sigma}^2 \geq 4|W_{\sigma}|A,
\end{equation}
where $|W_{\sigma}|$ denotes the area of the Wulff shape $W_{\sigma}$ associated with $\sigma$.

\begin{lemma}\label{1}
Let $\gamma$ be an embedded, closed, convex curve, and let $m>0$ be a smooth $2\pi$-periodic function with $m''+m>0$.
Then
\begin{equation}\label{2.11}
  \int_{\gamma}m ds \int_{\gamma}m\kappa_{\sigma}^{-\alpha+1}ds
  \leq
  \int_{\gamma}m\kappa_{\sigma}ds\int_{\gamma}m\kappa_{\sigma}^{-\alpha}ds
\end{equation}
\end{lemma}

\begin{proof}
From H\"older's inequality, we have
\begin{equation*}
  \begin{aligned}
  \int_{\gamma}mds
  &=
  \int_{\gamma}\left(m\kappa_{\sigma}\right)^{\frac{\alpha}{1+\alpha}}
  (m\kappa_{\sigma}^{-\alpha})^{\frac{1}{1+\alpha}}ds
  \\
  &\leq
  \left(\int_{\gamma}m\kappa_{\sigma}\,ds\right)^{\frac{\alpha}{1+\alpha}}
  \left(\int_{\gamma}m\kappa_{\sigma}^{-\alpha}ds\right)^{\frac{1}{1+\alpha}},
  \end{aligned}
\end{equation*}
and
\begin{equation*}
  \begin{aligned}
  \int_{\gamma}m\kappa_{\sigma}^{-\alpha+1}ds
  &=
  \int_{\gamma}(m\kappa_{\sigma})^{\frac{1}{1+\alpha}}
  (m\kappa_{\sigma}^{-\alpha})^{\frac{\alpha}{1+\alpha}}ds
  \\
  &\leq
  \left(\int_{\gamma}m\kappa_{\sigma}ds\right)^{\frac{1}{1+\alpha}}
  \left(\int_{\gamma}m\kappa_{\sigma}^{-\alpha}ds\right)^{\frac{\alpha}{1+\alpha}}.
  \end{aligned}
\end{equation*}
Multiplying the two inequalities above, we obtain \eqref{2.11}.
\end{proof}

\begin{lemma}\label{2}
Along the ALP flow \eqref{1.9}, the anisotropic length $L_{\sigma}(t)$ is preserved and the enclosed area $A(t)$ is nondecreasing.
\end{lemma}

\begin{proof}
A simple calculation  yields
\begin{equation}\label{2.14}
  \begin{aligned}
  \frac{dL_{\sigma}(t)}{dt}
  &=-\int_{\gamma}\kappa_{\sigma} Vds
  \\
  &=\int_{\gamma}m\kappa_{\sigma}^{-\alpha+1}ds
  -\frac{\int_{\gamma}m\kappa_{\sigma}^{-\alpha+1}ds}{\int_{\gamma}m\kappa_{\sigma}ds}
  \int_{\gamma}m\kappa_{\sigma}ds
  \\
  &=0,
  \end{aligned}
\end{equation}
and
\begin{equation}\label{2.15}
  \begin{aligned}
  \frac{dA(t)}{dt}
  &=-\int_{\gamma}Vds
  \\
  &=\int_{\gamma} m\kappa_{\sigma}^{-\alpha}ds
  -\frac{\int_{\gamma}m\kappa_{\sigma}^{-\alpha+1}ds}
  {\int_{\gamma}m\kappa_{\sigma}ds}\int_{\gamma}m ds
  \\
  &\geq0,
  \end{aligned}
\end{equation}
where the last inequality follows from \eqref{2.11}.
\end{proof}

\begin{lemma}\label{3}
Let $\alpha>0$, and let $\gamma_0$ be an embedded, closed, convex plane curve.
Then the ALP flow \eqref{1.9} admits unique smooth  convex solutions on a maximal time interval $[0,T)$.
It holds that either $T=\infty$, or $T<\infty$ and
$\limsup_{t\to T}\max_{\theta\in S^1}\kappa(\theta,t)=\infty$.
\end{lemma}

\begin{proof}
First, we can apply the classical Leray--Schauder fixed point theory to Problem \eqref{2.6} to prove the local unique existence of the flow by mimicking the proof in \cite{19}.
Then we use the continuation method to show the long-time existence of the flow.
The key point in the proof is to establish a priori estimate for $\omega$, that is, as long as the curvature does not blow up at any finite time $T$, i.e., $\sup_{S^1\times[0,T)}\kappa(\theta,t)\leqslant C(T)$ (or equivalently, $\sup_{S^1\times[0,t]} \kappa(\theta,t)\leqslant C(T)$ for any $t\in(0,T)$), there is a constant $\tilde{C}(T)$ such that $\sup_{S^1\times[0,T)} \omega(\theta,t)\leqslant \tilde{C}(T)$ (or equivalently, $\sup_{S^1\times[0,t]} \omega(\theta,t)\leqslant \tilde{C}(T)$ for any $t\in(0,T)$).
Indeed, once this estimate is established, we can further obtain gradient estimates and higher order estimates for $\omega$, thereby proving that the solution could be continued beyond time $T$.
It is worth noting that the upper bound estimate for $\omega$ also ensures that the convexity of evolving curves is preserved along the flow.

In the following, we provide a sketch of the proof for the a priori estimate of $\omega$.

For the flow (ALP), if $\alpha\geq1$, the upper bound estimate on $\omega$ can be obtained according to the arguments in Section 3.1, where there is no need to assume in advance that the flow exists for all time.
If $0<\alpha<1$, by applying the maximum principle to the equation \eqref{2.6}, we know that
the  maximum $\omega_{\max}(t):=\max_{S^1}\omega(\theta,t)$  satisfies
\begin{equation*}
  \frac{d\omega_{\max}}{dt}
  \leq\alpha\max_{S^1}\left(\frac{m+m_{\theta\theta}}{\varphi}\right)
  \omega_{\max}^{2-\frac{1}{\alpha}},
  \quad
  t\in(0,T).
\end{equation*}
This implies that
\begin{equation*}
  \omega_{\max}(t)
\leq
\left[\omega_{\max}^{\frac{1}{\alpha}-1}(0)+(1-\alpha)\max_{S^1}
\left(\frac{m+m_{\theta\theta}}{\varphi}\right)t\right]^{\frac{\alpha}{1-\alpha}},
\quad
t\in(0,T).
\end{equation*}
The proof is done.
\end{proof}

\section{The curvature estimate for length-preserving curvature flow}

To establish the desired estimates, we follow the approach adopted by Wang in \cite{34} in the study of inverse curvature flows.
Indeed, we shall prove the time-independent upper bound for $\omega =
\kappa^{-\alpha}_{\sigma}$ in the cases $\alpha\geq1$ and $0<\alpha<1$ separately.
For $\alpha\geq1$, we construct an auxiliary function and apply the maximum principle to obtain the point-wise gradient estimate, and then use this estimate to deduce upper bound for $\omega$ by combining with the boundedness of length.
In the case $0<\alpha<1$, assuming the global existence of the flow, we use the energy method to deduce an upper bound for the integral of $\omega^{1+\frac{1}{\alpha}}$.
The pointwise upper bound for $\omega$ is then achieved by using Moser iteration.

\subsection{The upper bound on \texorpdfstring{$\kappa_\sigma^{-\alpha}$}
{kappa-sigma to the power -alpha} when \texorpdfstring{$\alpha\geq1$}{alpha >= 1}
for the ALP flow}

\begin{lemma}\label{9}
Under the ALP flow \eqref{1.9} with $\alpha>1$, the following estimate holds:
\begin{equation*}
  \max_{S^1\times[0,t]}\Phi
\leq
\max\left\{\max_{S^1\times\{0\}}\Phi,(1+M_1^2)\max_{S^1\times[0,t]}u^2\right\},
\end{equation*}
where $u=m\omega$, $\Phi=u^2+u_{\theta}^2$ and $M_1$ is independent of time.
\end{lemma}

\begin{proof}
Since $u=m\omega$, we obtain
\begin{equation}\label{3.1}
  u_t
  =\frac{\alpha m^{\frac{1}{\alpha}}}{\varphi}
  u^{1-\frac{1}{\alpha}}\left(u_{\theta\theta}+u
  -\left(m+m_{\theta\theta}\right)\lambda\right),
\end{equation}
and
\begin{equation}\label{3.2}
\begin{aligned}\
  u_{\theta t}
  =&
  \frac{\alpha m^{\frac{1}{\alpha}}}{\varphi}
  u^{1-\frac{1}{\alpha}}
  \left(u_{\theta\theta\theta}+u_{\theta}
  -(m+m_{\theta\theta})_{\theta}\lambda\right)
  \\
  &+
  \left(\frac{1}{\alpha}\frac{m_{\theta}}{m}
  -\frac{\varphi_{\theta}}{\varphi}
  +\left(1-\frac{1}{\alpha}\right)\frac{u_{\theta}}{u}\right)u_t.
\end{aligned}
\end{equation}
A direct calculation gives
\begin{equation*}
  \Phi_{\theta}=2u_{\theta}\left(u+u_{\theta\theta}\right),
\end{equation*}
and
\begin{equation*}
  \Phi_{\theta\theta}
  =2u_{\theta\theta}\left(u+u_{\theta\theta}\right)
  +2u_{\theta}\left(u_{\theta}+u_{\theta\theta\theta}\right).
\end{equation*}
Using \eqref{3.1} and \eqref{3.2}, we obtain
\begin{equation}\label{3.3}
\begin{aligned}
\Phi_t
=&2uu_t+2u_{\theta}u_{\theta t}
\\
=&
2\frac{\alpha m^{\frac{1}{\alpha}}}{\varphi}u^{1-\frac{1}{\alpha}}
u_{\theta}(u_{\theta\theta\theta}+u_{\theta})
-2\frac{\alpha m^{\frac{1}{\alpha}}}{\varphi}u^{1-\frac{1}{\alpha}}
(m+m_{\theta\theta})_{\theta}u_{\theta}\lambda
\\
&+
\left(2u+2\left(1-\frac1\alpha\right)\frac{u_\theta^2}{u}
+2\left(\frac{m_{\theta}}{\alpha m}
-\frac{\varphi_{\theta}}{\varphi}\right)u_{\theta}\right)u_t
\\
=&
\frac{\alpha m^{\frac{1}{\alpha}}}{\varphi}u^{1-\frac{1}{\alpha}}
\left(\Phi_{\theta\theta}-2u_{\theta\theta}(u_{\theta\theta}+u)\right)
-2\frac{\alpha m^{\frac{1}{\alpha}}}{\varphi}
u^{1-\frac{1}{\alpha}}(m+m_{\theta\theta})_{\theta}u_{\theta}\lambda
\\
&+
\frac{\alpha m^{\frac{1}{\alpha}}}{\varphi}u^{1-\frac{1}{\alpha}}
\left(2u+2\left(1-\frac{1}{\alpha}\right)\frac{u_{\theta}^2}{u}
+2\left(\frac{m_{\theta}}{\alpha m}
-\frac{\varphi_{\theta}}{\varphi}\right)u_{\theta}\right)
\left(u_{\theta\theta}+u-(m+m_{\theta\theta})\lambda\right).
\end{aligned}
\end{equation}
Fix any $t<T$. Consider the evolution of $\Phi$ on $S^1\times[0,t]$.
First, we assume that $\max_{S^1\times[0,t]}\Phi$ is attained at $(\theta_0,t_0)\in S^1\times(0,t]$.
Then we have
\begin{equation*}
  0=\Phi_{\theta}
  =2u_{\theta}\left(u+u_{\theta\theta}\right).
\end{equation*}
If $u_{\theta}(\theta_0,t_0)=0$,
then
\begin{equation}\label{3.5}
  \Phi(\theta_0,t_0)=u^2(\theta_0,t_0).
\end{equation}
If $u_{\theta}(\theta_0,t_0)\neq0$, then  $(u_{\theta\theta}+u)(\theta_0,t_0)=0$.
Then we have
\begin{equation*}
  \left(u_{\theta\theta}+u-\left(m+m_{\theta\theta}\right)\lambda\right)(\theta_0,t_0)
  =-(m+m_{\theta\theta})(\theta_0)\lambda(t_0).
\end{equation*}
Notice that at the point $(\theta_0,t_0)$, we have $\Phi_t\geq0$, $\Phi_{\theta\theta}\leq0$ and the nonlocal term $\lambda(t_0)>0$.
From the equation \eqref{3.3} we derive that
\begin{equation*}
\begin{split}
0 \leq \Phi_t
\leq&
-2\frac{\alpha m^{\frac{1}{\alpha}}}{\varphi}u^{1-\frac{1}{\alpha}}\lambda(t_0)
\Bigg(\left(m+m_{\theta\theta}\right)u
+\left(1-\frac{1}{\alpha}\right)\left(m+m_{\theta\theta}\right)\frac{u_{\theta}^2}{u}
\\
&
+\left(m+m_{\theta\theta}\right)\left(\frac{(m+m_{\theta\theta})_{\theta}}{m+m_{\theta\theta}}
+\frac{m_{\theta}}{\alpha m}
-\frac{\varphi_{\theta}}{\varphi}\right)u_{\theta}\Bigg)
\quad
\text{at }(\theta_0,t_0).
\end{split}
\end{equation*}
A computation gives
\begin{equation*}
  \begin{aligned}
  \left(1-\frac{1}{\alpha}\right)\left(\frac{\Phi}{u^2}-1\right)
  \pm
  \left(\frac{(m+m_{\theta\theta})_{\theta}}{m+m_{\theta\theta}}
  +\frac{m_\theta}{\alpha m}-\frac{\varphi_{\theta}}{\varphi}\right)
  \sqrt{\frac{\Phi}{u^2}-1}+1
  \leq0
  \quad
  \text{at } (\theta_0,t_0).
\end{aligned}
\end{equation*}
Thus, the value  $\sqrt{\frac{\Phi}{u^2}-1}$ lies between the two roots
\begin{equation*}
  \frac{\mp\alpha \left(\frac{(m+m_{\theta\theta})_{\theta}}{m+m_{\theta\theta}}
  +\frac{m_\theta}{\alpha m}-\frac{\varphi_{\theta}}{\varphi}\right)
  \pm
  \sqrt{\left(\alpha \left(\frac{(m+m_{\theta\theta})_{\theta}}{m+m_{\theta\theta}}
  +\frac{m_{\theta}}{\alpha m}-\frac{\varphi_{\theta}}{\varphi}\right)\right)^2
  -4\alpha(\alpha-1)}}{2(\alpha-1)}
  \quad
  \text{at } (\theta_0,t_0).
\end{equation*}
In this case, there exists a constant $M_1$ depending only on $m$, $\varphi$ and $\alpha$ such that
\begin{equation*}
   \frac{\Phi}{u^2} \leq 1+M_1^2
  \quad
  \text{at } (\theta_0,t_0),
\end{equation*}
i.e.,
\begin{equation}\label{3.7}
  \Phi(\theta_0,t_0) \leq (1+M_1^2)u^2
  \quad
  \text{at }(\theta_0,t_0).
\end{equation}

Combining the estimates \eqref{3.5} and \eqref{3.7} with the possibility that the maximum of $\Phi$ is attained at some point $(\theta_0,0)$, we obtain the estimates
\begin{equation}\label{3.8}
  \max_{S^1\times[0,t]}\Phi
  \leq
  \max\left\{\max_{ S^1\times\{0\}}\Phi,(1+M_1^2)\max_{S^1\times[0,t]}u^2\right\}.
\end{equation}
This completes the proof.
\end{proof}

\begin{lemma}\label{10}
Under the ALP flow \eqref{1.9} with $\alpha=1$, the following estimate holds:
\begin{equation*}
  \sup_{S^1\times[0,t]}\Psi
  \leq
  \max\left\{\max_{S^1\times\{0\}}\Psi, (2+M_2^2)\sup_{S^1\times[0,t]}u^2\right\},
\end{equation*}
where $u=m\omega$, $\Psi=u_{\theta}^2+2u^2$ and $M_2$ is independent of time.
\end{lemma}

\begin{proof}
When $\alpha=1$, $\omega$  satisfies the equation
\begin{equation*}
  \omega_t=\frac{1}{\varphi}\left(u_{\theta\theta}+u-(m+m_{\theta\theta})\lambda\right).
\end{equation*}
Then
\begin{equation}\label{3.9}
\begin{aligned}
  u_t
  =\frac{m}{\varphi}u_{\theta\theta}+\frac{m}{\varphi}u
  -\frac{m(m+m_{\theta\theta})}{\varphi}\lambda,
\end{aligned}
\end{equation}
and
\begin{equation}\label{3.10}
\begin{aligned}
  u_{\theta t}
  =\frac{m}{\varphi}u_{\theta\theta\theta}
  +\left(\frac{m}{\varphi}\right)_{\theta}u_{\theta\theta}
  +\frac{m}{\varphi}u_{\theta}
  +\left(\frac{m}{\varphi}\right)_{\theta}u
  -\left(\frac{m(m+m_{\theta\theta})}{\varphi}\right)_{\theta}\lambda.
\end{aligned}
\end{equation}

A direct computation gives
\begin{equation*}
  \Psi_{\theta}=2u_{\theta}(2u+u_{\theta\theta}),
\end{equation*}
and
\begin{equation*}
  \Psi_{\theta\theta}
  =2u_{\theta\theta}(2u+u_{\theta\theta})+2u_{\theta}(2u_{\theta}+u_{\theta\theta\theta}).
\end{equation*}
It follows from \eqref{3.9} and \eqref{3.10} that
\begin{equation*}
  \begin{aligned}
  \Psi_t
  &=
  4uu_t+2u_{\theta}u_{\theta t}
  \\
  &=
  4\frac{m}{\varphi}uu_{\theta\theta}+4\frac{m}{\varphi}u^2
  -4\frac{m(m+m_{\theta\theta})}{\varphi}\lambda u
  +2\frac{m}{\varphi}u_{\theta}u_{\theta\theta\theta}
  +2\left(\frac{m}{\varphi}\right)_{\theta}u_{\theta}u_{\theta\theta}
  \\
  &\quad
  +2\frac{m}{\varphi}u_{\theta}^2+2\left(\frac{m}{\varphi}\right)_{\theta}uu_{\theta}
  -2\left(\frac{m(m+m_{\theta\theta})}{\varphi}\right)_{\theta}\lambda u_{\theta}
   \\
  &=
  \frac{m}{\varphi}\Psi_{\theta\theta}+\left(\frac{m}{\varphi}\right)_{\theta}\Psi_{\theta}
  -2\frac{m}{\varphi}u_{\theta\theta}^2-2\frac{m}{\varphi}u_{\theta}^2
  -2\left(\frac{m}{\varphi}\right)_{\theta}uu_{\theta}+4\frac{m}{\varphi}u^2
  \\
  &\quad
  -2\left(\frac{m(m+m_{\theta\theta})}{\varphi}\right)_{\theta}\lambda u_{\theta}
  -4\frac{m(m+m_{\theta\theta})}{\varphi} \lambda u
   \\
   &\leq
   \frac{m}{\varphi}\Psi_{\theta\theta}+\left(\frac{m}{\varphi}\right)_{\theta}\Psi_{\theta}
  -2\frac{m}{\varphi}u_{\theta}^2
  -2\left(\frac{m}{\varphi}\right)_{\theta}uu_{\theta}+4\frac{m}{\varphi}u^2
  -2\left(\frac{m(m+m_{\theta\theta})}{\varphi}\right)_{\theta}\lambda u_{\theta}.
\end{aligned}
\end{equation*}
Similar to the computation in the proof of Lemma~\ref{9}, there exists a constant $M_2>0$ such that
\begin{equation*}
  \sup_{S^1\times[0,t]}\Psi
  \leq
  \max\left\{\max_{S^1\times\{0\}}\Psi, (2+M_2^2)\max_{S^1\times[0,t]}u^2\right\}.
\end{equation*}
This completes the proof.
\end{proof}

\begin{lemma}\label{11}
Consider the ALP flow \eqref{1.9} with $\alpha\geq1$.
Assume that $\omega=\kappa_{\sigma}^{-\alpha}$ and
\begin{equation*}
  \omega(\theta_0,t_0)=\max_{S^1\times[0,t_0]}\omega,
\end{equation*}
for some $(\theta_0,t_0)\in S^1\times(0,T)$.
Then for any $\mu\in(0,1)$, there exists a constant $\delta_0>0$, independent of $t_0$, such that
\begin{equation*}
  (1-\mu)\omega(\theta_0,t_0)\leq\omega(\theta,t_0)+\mu M_3,
\end{equation*}
for all $\theta\in(\theta_0-\delta_0,\theta_0+\delta_0)$, where $M_3$ is a constant only depending on $M_1,M_2$ and the initial data.
\end{lemma}

\begin{proof}
An easy integration gives that
\begin{equation*}
  \begin{aligned}
\omega(\theta_0,t_0)
&\leq
\omega(\theta,t_0)+\left|\int_{\theta}^{\theta_0}\omega_{\theta}(\xi,t_0)d\xi\right|
\\
&\leq
\omega(\theta,t_0)+|\theta-\theta_0|\max_{\theta\in S^1}|\omega_{\theta}(\theta,t_0)| .
\end{aligned}
\end{equation*}
Combining Lemma~\ref{9} and \ref{10}, we obtain
\begin{equation*}
  \begin{aligned}
  \omega(\theta_0,t_0) \leq \omega(\theta,t_0)+\mu\omega(\theta_0,t_0)+\mu M_3.
\end{aligned}
\end{equation*}
This completes the proof.
\end{proof}

\begin{lemma}\label{12}
Consider the ALP flow \eqref{1.9} with $\alpha\geq1$.
There holds the estimate
\begin{equation*}
   \sup_{S^1\times[0,T)}\omega\leq M_4,
\end{equation*}
for some constant $M_4$ independent of time.
\end{lemma}

\begin{proof}
If the conclusion does not hold, then we can find a sequence $\{t_j\}_{j=1}^{\infty}\to T$ such that $\max_{S^1} \omega(\theta,t_j)$ goes to infinity as $j\to\infty$.
Using Lemma~\ref{11}, we deduce that
\begin{equation*}
 L_\sigma(t_j)
 =\int_0^{2\pi}\sigma\varphi\omega^{\frac{1}{\alpha}}(\theta,t_j)d\theta
 \longrightarrow\infty,
 \quad\text{as }j\to\infty.
\end{equation*}
This contradicts to the fact that $L_{\sigma}(t)\leq L_{\sigma}(0)$ for any $t\in[0,T)$.
The proof is done.
\end{proof}

\subsection{The upper bound on \texorpdfstring{$\omega$}{omega} when \texorpdfstring{$0<\alpha<1$}{0 < alpha < 1} for the ALP flow}

\begin{lemma}\label{13}
Consider the ALP flow \eqref{1.9} with $0<\alpha<1$.
If the flow exists for all time, then for any fixed $d_0>0$, there is a sequence $\{t_j\}_{j=1}^{\infty}$ with $t_j\in[(j-1)d_0,jd_0)$ and $j_0$ such that
\begin{equation*}
  \sup_{j\geq j_0}\int_{\gamma(\cdot,t_j)}m\omega ds\leq M_5,
\end{equation*}
for some constant $M_5>0$ independent of time.
\end{lemma}

\begin{proof}
From the evolution equation of $A(t)$, it follows that
\begin{equation*}
\begin{aligned}
A(t)-A(0)=\int_0^t\Bigg[\int_{\gamma(\cdot,\tau)}m\omega ds
-\frac{\int_{\gamma(\cdot,\tau)}mds}{\int_0^{2\pi}m\varphi d\theta}
\int_{\gamma(\cdot,\tau)}m\omega^{1-\frac{1}{\alpha}}ds\Bigg]d\tau.
\end{aligned}
\end{equation*}
The isoperimetric inequality gives a time-independent upper bound on $A(t)$.
Since $A(t)$ is non-decreasing in time, we know that the limit $\lim_{t\to T} A(t)$
exists and is finite.
If $T=\infty$, we have
\begin{equation*}
  \int_0^{\infty} A'(\tau)d\tau<\infty.
\end{equation*}
Denote
\begin{equation*}
  f(\tau):=
  \int_{\gamma(\cdot,\tau)}m\omega ds
-\frac{\int_{\gamma(\cdot,\tau)}mds}{\int_0^{2\pi}m\varphi d\theta}
\int_{\gamma(\cdot,\tau)}m\omega^{1-\frac{1}{\alpha}}ds.
\end{equation*}
Then $f(\tau)=A'(\tau)\geq0$.
The integral $\int_0^\infty f(\tau)d\tau<\infty$ implies that for any given $d_0>0$ we have
\begin{equation*}
  \lim_{j\to\infty}\int_{(j-1)d_0}^{jd_0}f(\tau)d\tau=0.
\end{equation*}
By the mean value theorem, we can conclude that there exists a sequence
$\{\tau_j\}_{j=1}^{\infty}$ with $\tau_j\in[(j-1)d_0,jd_0)$ such that $f(\tau_j)\to0$, as $j\to\infty$.
That is to say, when $j\to\infty$ we have
\begin{equation*}
  \int_{\gamma(\cdot,\tau_j)}m\omega ds
-\frac{\int_{\gamma(\cdot,\tau_j)}mds}{\int_0^{2\pi}m\varphi d\theta}
\int_{\gamma(\cdot,\tau_j)}m\omega^{1-\frac{1}{\alpha}}ds
\to 0
\end{equation*}
Therefore, for any $\varepsilon>0$ there exists a $j_0$ depending on $\varepsilon$ such that
\begin{equation}\label{3.10*}
  \int_{\gamma(\cdot,\tau_j)}m\omega ds
-\frac{\int_{\gamma(\cdot,\tau_j)}mds}{\int_0^{2\pi}m\varphi d\theta}
\int_{\gamma(\cdot,\tau_j)}m\omega^{1-\frac{1}{\alpha}}ds
\leq\varepsilon,
\quad
\forall j\geq j_0.
\end{equation}

We use H\"older's inequality to obtain
\begin{equation*}
  \begin{aligned}
\int_{\gamma(\cdot,t)}m\omega^{1-\frac{1}{\alpha}}ds
&=
\int_{\gamma(\cdot,t)}m^{\alpha}\left(m\omega^{-\frac{1}{\alpha}}\right)^{1-\alpha}ds
\\
&\leq
\left(\int_{\gamma(\cdot,t)}m ds\right)^{\alpha}
\left(\int_{\gamma(\cdot,t)}m\omega^{-\frac{1}{\alpha}}ds\right)^{1-\alpha}
\\
&\leq
\left[\left(\max_{S^1}\frac{m}{\sigma}\right)L_{\sigma}(0)\right]^{\alpha}
\left(\int_0^{2\pi}m\varphi d\theta\right)^{1-\alpha}.
\end{aligned}
\end{equation*}
Thus the inequality \eqref{3.10*} becomes into
\begin{equation*}
  \int_{\gamma(\cdot,\tau_j)}m\omega ds
\leq
\varepsilon+
\left[\left(\max_{S^1}\frac{m}{\sigma}\right)L_{\sigma}(0)\right]^{1+\alpha}
\left(\int_0^{2\pi}m\varphi d\theta\right)^{-\alpha},
\quad
\forall j\geq j_0.
\end{equation*}
If $\varepsilon=1$, then we obtain the desired estimate by taking
$M_5:=1+\left[\left(\max_{S^1}\frac{m}{\sigma}\right)L_{\sigma}(0)\right]^{1+\alpha}
\left(\int_0^{2\pi}m\varphi d\theta\right)^{-\alpha}$.
\end{proof}

\begin{lemma}\label{14}
Consider the ALP flow \eqref{1.9} with $0<\alpha<1$, and set $F(t):=\int_0^{2\pi}m\varphi\omega^{1+\frac{1}{\alpha}}d\theta$.
Then $F(t)$ satisfies
\begin{equation}\label{3.10**}
  F'(t)\leq M_6F(t),
\quad
\forall t\in[0,T),
\end{equation}
where $M_6$ is independent of time.
\end{lemma}

\begin{proof}
Using the evolution equation of $\omega$, we obtain
\begin{equation*}
  \begin{aligned}
\frac{dF}{dt}
&=
\left(1+\frac{1}{\alpha}\right)
\int_0^{2\pi}m\varphi\omega^{\frac{1}{\alpha}}\omega_td\theta
\\
&=(\alpha+1)\int_0^{2\pi}m\omega\left(m\omega_{\theta\theta}
+2m_{\theta}\omega_{\theta}+\left(m+m_{\theta\theta}\right)(\omega-\lambda)\right)d\theta
\\
&=(\alpha+1)\left(-\int_0^{2\pi}m^2\omega_{\theta}^2d\theta
+\int_0^{2\pi}m(m+m_{\theta\theta})\omega^2d\theta
-\lambda\int_0^{2\pi}m(m+m_{\theta\theta})\omega d\theta\right)
\\
&\leq
(\alpha+1)\max_{S^1}\left(\frac{m+m_{\theta\theta}}{\varphi}\right)
\int_0^{2\pi}m\varphi\omega^2d\theta.
\end{aligned}
\end{equation*}

By H\"older's inequality, we have
\begin{equation*}
  \int_0^{2\pi}m\varphi\omega^2d\theta
\leq
F(t)^{\frac{2\alpha}{1+\alpha}}
\left(\int_0^{2\pi}m\varphi\,d\theta\right)^{\frac{1-\alpha}{1+\alpha}},
\end{equation*}
and
\begin{equation*}
  \left(\min_{S^1}\frac{m}{\sigma}\right)L_{\sigma}(0)\leq \int_{\gamma}mds
=\int_0^{2\pi}m\varphi\omega^{\frac{1}{\alpha}}d\theta
\leq
F(t)^{\frac1{\alpha+1}}
\left(\int_0^{2\pi}m\varphi d\theta\right)^{\frac{\alpha}{\alpha+1}}.
\end{equation*}
Since $0<\alpha<1$, it follows that
\begin{equation*}
  \int_0^{2\pi}m\varphi\omega^2d\theta
\leq
F(t)F(t)^{-\frac{1-\alpha}{1+\alpha}}
\left(\int_0^{2\pi}m\varphi d\theta\right)^{\frac{1-\alpha}{1+\alpha}}
\leq
\left(\frac{\int_0^{2\pi}m\varphi d\theta}{\left(\min_{S^1}\frac{m}{\sigma}\right)
L_{\sigma}(0)}\right)^{1-\alpha}F(t).
\end{equation*}
Therefore,
\begin{equation*}
  \frac{dF}{dt}
\leq (\alpha+1)\max_{S^1}\frac{m+m_{\theta\theta}}{\varphi}
\left(\frac{\int_0^{2\pi}m\varphi\,d\theta}{\left(\min_{S^1}\frac{m}{\sigma}\right)
L_{\sigma}(0)}\right)^{1-\alpha}F(t)
:=M_6 F(t)
\end{equation*}

\end{proof}

\begin{lemma}\label{15}
Consider the ALP flow \eqref{1.9} with $0<\alpha<1$.
If the solution exists for all time, then there exists a time-independent constant
$M_7>0$ such that
\begin{equation*}
  \int_0^{2\pi}\omega^{1+\frac1\alpha}(\theta,t)d\theta\leq M_7,
\quad
\forall t\geq0.
\end{equation*}
\end{lemma}

\begin{proof}
We note that
\begin{equation*}
  \int_{\gamma}m\omega ds
=\int_0^{2\pi}m\varphi\omega^{1+\frac{1}{\alpha}}d\theta
=F(t).
\end{equation*}
Since $F(t)$ satisfies the ODE inequality \eqref{3.10**}, we know that if $F(0)\leq M_5$, then there exists a $\delta_0>0$ such that
\begin{equation*}
  F(t)\leq2M_5,
\qquad
t\in[0,\delta_0].
\end{equation*}
Choose $d_0=\frac{\delta_0}{2}$, and then consider the  sequence $\{t_j\}_{j=1}^{\infty}$ with $t_j\in[(j-1)d_0,jd_0)$  such that
\begin{equation*}
  F(t_j)\leq M_5,
\quad
j\geq j_0.
\end{equation*}
Using the above estimate, we find that
\begin{equation*}
  F(t)\leq2M_5,
\quad
t\in[t_j,t_j+2d_0],
\quad j\geq j_0.
\end{equation*}
which implies that
\begin{equation*}
  F(t)\leq2M_5,
\quad
t\geq t_{j_0}.
\end{equation*}
Then the conclusion holds if we set
\begin{equation*}
  M_7:=\frac{1}{\min_{S^1}(m\varphi)}
\max\left\{\max_{0\leq t\leq t_{j_0}}F(t),2M_5\right\}.
\end{equation*}
\end{proof}

Next, following the proof of Lemma~3.7 in~\cite{34}, we apply Moser iteration together with the GN interpolation inequality to obtain a uniform $L^\infty$ bound for $\omega=\kappa_{\sigma}^{-\alpha}$ from the integral estimate in Lemma~\ref{15}.

\begin{lemma}\label{16}
Consider the ALP flow \eqref{1.9} with $0<\alpha<1$.
If the flow exists for all time, then there exists a constant $M_8$ independent of time such that
\begin{equation*}
  \omega(\theta,t)\leq M_8,
  \quad
  \forall (\theta,t)\in S^1\times[0,\infty).
\end{equation*}
\end{lemma}

\begin{proof}
Set $q=1-\frac{1}{\alpha}<0$.
By \eqref{3.1}, we have
\begin{equation}\label{3.14}
  u_t=\frac{\alpha m^{\frac{1}{\alpha}}}{\varphi}u^q
  \bigl(u_{\theta\theta}+u -(m+m_{\theta\theta})\lambda\bigr).
\end{equation}
By Lemma~\ref{15}, we obtain
\begin{equation}\label{3.15}
\begin{aligned}
 \int_0^{2\pi} u^{2-q}d\theta&=\int_0^{2\pi}(m\omega)^{1+\frac{1}{\alpha}}d\theta
 \leq C,
 \\
 \int_0^{2\pi} u^2d\theta&\leq(2\pi)^{\frac{-q}{2-q}}
 \left(\int_0^{2\pi} u^{2-q}d\theta\right)^{\frac{2}{2-q}}
 \leq C,
\end{aligned}
\end{equation}
for all $t\geq0$.

\medskip
\noindent\textbf{First step.}
All constants $\tilde c_i$ ($1\leq i\leq21$) appearing below in this section are independent of time.
Choosing $r>0$ such that $2<q+r<4$ and setting $v=u^{\frac{q+r}{2}}$ and $b=\frac{q+r-2}{q+r+2}\in(0,1)$, we obtain
\begin{equation}\label{3.16}
\begin{aligned}
 \frac1r\frac{d}{dt}
 \int_0^{2\pi}\frac{\varphi}{m^{\frac{1}{\alpha}}}u^rd\theta
 &=
 \alpha\int_0^{2\pi}u^{q+r-1}
 \bigl(u_{\theta\theta}+u-(m+m_{\theta\theta})\lambda(t)\bigr)d\theta
 \\
 &=
 -\alpha(q+r-1)\int_0^{2\pi}u^{q+r-2}u_{\theta}^2d\theta+\alpha\int_0^{2\pi}u^{q+r}d\theta
  \\
 &\quad
 -\alpha\lambda\int_0^{2\pi}(m+m_{\theta\theta})u^{q+r-1}d\theta
 \\
 &\leq
 -\tilde c_1\int_0^{2\pi}v_{\theta}^2d\theta+\alpha\int_0^{2\pi}v^2d\theta,
 \quad
 \tilde c_1=\frac{4\alpha(q+r-1)}{(q+r)^2}.
\end{aligned}
\end{equation}

By the GN interpolation inequality, we have
\begin{equation}\label{3.17}
 \alpha\int_0^{2\pi}v^2d\theta
 =\alpha\|v\|_2^2
 \leq
 \tilde c_2\|v_{\theta}\|_2^{2b}\|v\|_{\frac{4}{q+r}}^{2(1-b)}
 +\tilde c_3\|v\|_{\frac{4}{q+r}}^2.
\end{equation}
By estimate \eqref{3.15}, we obtain
\begin{equation*}
  \|v\|_{\frac{4}{q+r}}
 =\left(\int_0^{2\pi}u^2d\theta\right)^{\frac{q+r}{4}}<C,
\end{equation*}
and
\begin{equation}\label{3.18}
 \alpha\int_0^{2\pi}v^2d\theta
 \leq
 \tilde c_4\|v_{\theta}\|_2^{2b}+\tilde c_5.
\end{equation}

Next, by Young's inequality for any positive $A, B, \varepsilon$:
\begin{equation}\label{3.18*}
  AB \leq \varepsilon\frac{A^{\zeta}}{\zeta}+\varepsilon^{-\frac{\xi}{\zeta}}\frac{B^{\xi}}{\xi},
\quad
\frac{1}{\zeta}+\frac{1}{\xi}=1,
\quad \zeta,\xi>0,
\end{equation}
we have
\begin{equation*}
  \tilde c_4\|v_{\theta}\|_2^{2b}
 \leq
 \frac{\tilde c_1}{2}\|v_{\theta}\|_2^2
 +(1-b)\tilde c_4^{\frac{1}{1-b}}\left(\frac{2b}{\tilde c_1}\right)^{\frac{b}{1-b}}.
\end{equation*}
It follows from \eqref{3.18}  that
\begin{equation*}
  \alpha\int_0^{2\pi}v^2d\theta
 \leq
 \frac{\tilde c_1}{2}\|v_{\theta}\|_2^2+\tilde c_6.
\end{equation*}
Hence, for $2<q+r<4$, we obtain
\begin{equation}\label{3.19}
 \frac{1}{r}\frac{d}{dt}\int_0^{2\pi}\frac{\varphi}{m^{\frac{1}{\alpha}}}u^rd\theta
 \leq
 -\frac{\tilde c_1}{2}\int_0^{2\pi}v_{\theta}^2d\theta+\tilde c_6.
\end{equation}

On the other hand, since $q<0$, H\"older's inequality gives
\begin{equation}\label{3.20}
\begin{aligned}
 \int_0^{2\pi}\frac{\varphi}{m^{\frac{1}{\alpha}}}u^rd\theta
 &\leq
 \left(\max_{S^1}\frac{\varphi}{m^{\frac{1}{\alpha}}}\right)
  \int_0^{2\pi}u^{q+r}u^{-q}d\theta
  \\
 &\leq
 \left(\max_{S^1}\frac{\varphi}{m^{\frac{1}{\alpha}}}\right)
  \|v\|_{2-q}^2\|u^{-q}\|_{\frac{2-q}{-q}}.
\end{aligned}
\end{equation}
As $1<\frac{4}{q+r}<2-q$, we conclude from estimate \eqref{3.15} and the GN interpolation inequality that
\begin{equation*}
\left(\max_{S^1}\frac{\varphi}{m^{\frac{1}{\alpha}}}\right)
\|u^{-q}\|_{\frac{2-q}{-q}}\|v\|_{2-q}^2
\leq
\tilde c_7\|v_\theta\|_2^{2\eta}+\tilde c_8,
\end{equation*}
where $\eta$ satisfies
\begin{equation*}
\eta=\frac{(q+r)(2-q)-4}{(q+r+2)(2-q)}\in(0,1).
\end{equation*}
Applying \eqref{3.18*} again, we obtain
\begin{equation*}
\begin{aligned}
\widetilde c_7\|v_\theta\|_2^{2\eta}
\leq
\frac{\widetilde c_1}{2}\|v_\theta\|_2^2
+(1-\eta)\widetilde c_7^{\frac{1}{1-\eta}}
\left(\frac{2\eta}{\widetilde c_1}\right)^{\frac{\eta}{1-\eta}}.
\end{aligned}
\end{equation*}
Substituting this estimate into \eqref{3.20}, we obtain
\begin{equation*}
\int_0^{2\pi}\frac{\varphi}{m^{\frac{1}{\alpha}}}u^r d\theta
\leq
\frac{\widetilde c_1}{2}\|v_\theta\|_2^2+\widetilde c_9,
\end{equation*}
Combining this inequality with \eqref{3.19}, we obtain
\begin{equation*}
  \frac{1}{r}\frac{d}{dt}
 \int_0^{2\pi}\frac{\varphi}{m^{\frac{1}{\alpha}}}u^rd\theta
 +\int_0^{2\pi}\frac{\varphi}{m^{\frac{1}{\alpha}}}u^rd\theta
 \leq
 \tilde c_{10},
 \quad
 \tilde c_{10}:=\tilde c_6+\tilde c_9,
\end{equation*}
for all time $t\in[0,\infty)$.
In particular, there exists a constant $C$ such that
\begin{equation}\label{3.22}
 \int_0^{2\pi}\frac{\varphi}{m^{\frac{1}{\alpha}}}u^rd\theta\leq C,
\end{equation}
for all time $t \in [0,\infty)$. Note that here $r \in (2-q,4-q)$ and so we have increased the exponent from $2-q$ to $r$.
All we have used are some useful inequalities and interpolations.

\medskip
\noindent\textbf{Second step.}
Let $v_k=u^{\frac{q+r_k}{2}}$.
Now choose a number $s\in(1,2)$ and define a positive increasing sequence $\{r_k\}_{k=0}^{\infty}$, $r_0\in(2-q,4-q)$, satisfying
\begin{equation*}
 q+r_k=\frac{2}{s} r_{k-1},\quad k=1,2,3\ldots
\end{equation*}
By
\begin{equation*}
  r_k=\left(\frac{2}{s}\right)^k r_0-q\frac{(\frac{2}{s})^k-1}{\frac{2}{s}-1},
  \quad
  q<0,
\end{equation*}
there exist two positive constants $\tilde c_{11}, \tilde c_{12}$ independent of $k$ such that
\begin{equation}\label{3.23}
 \tilde c_{11}\left(\frac{2}{s}\right)^k
 \leq r_k\leq\tilde c_{12}\left(\frac{2}{s}\right)^k,
 \quad
 \forall k.
\end{equation}
Similar to \eqref{3.16} and by
\begin{equation*}
  \frac{4\alpha r_k(q+r_k-1)}{(q+r_k)^2}
 =4\alpha\frac{r_k}{q+r_k}\left(1-\frac{1}{q+r_k}\right)>2\alpha,
 \quad
 \forall k.
\end{equation*}
Hence we have
\begin{equation}\label{3.24}
 \frac{d}{dt}\int_0^{2\pi}\frac{\varphi}{m^{\frac{1}{\alpha}}}u^{r_k}d\theta
 \leq
 -2\alpha\int_0^{2\pi}(v_k)_{\theta}^2d\theta+\alpha r_k\int_0^{2\pi}v_k^2d\theta.
\end{equation}
By H\"older's inequality and the GN-inequality, we deduce that
\begin{equation*}
  \int_0^{2\pi}v_k^2d\theta\leq(2\pi)^{\frac{1}{2}}\|v_k\|_4^2,
\end{equation*}
and
\begin{equation}\label{3.25}
 \|v_k\|_4^2
 \leq
 \tilde c_{13}\|(v_k)_{\theta}\|_2^{2\beta}\|v_k\|_s^{2(1-\beta)}
 +\tilde c_{14}\|v_k\|_s^2,
\end{equation}
where $\beta=\frac{4-s}{2(s+2)}$.
By Young's inequality \eqref{3.18*} again we get
\begin{equation}
\begin{aligned}
\alpha r_k\int_0^{2\pi}v_k^2d\theta
&\leq
\alpha(2\pi)^{\frac{1}{2}}\widetilde c_{13}r_k\|(v_k)_{\theta}\|_2^{2\beta}\|v_k\|_s^{2(1-\beta)}
+\alpha(2\pi)^{\frac{1}{2}}\widetilde c_{14}r_k\|v_k\|_s^2
\\
&\leq
\alpha\|(v_k)_{\theta}\|_2^2+C r_k^{\frac{1}{1-\beta}}\|v_k\|_s^2
+\alpha(2\pi)^{\frac{1}{2}}\widetilde c_{14}r_k\|v_k\|_s^2
\\
&\leq
\alpha\|(v_k)_{\theta}\|_2^2+\widetilde c_{15}r_k^{\frac{1}{1-\beta}}\|v_k\|_s^2
\\
&=
\alpha\int_0^{2\pi}(v_k)_\theta^2d\theta
+\widetilde c_{15}r_k^{\frac{1}{1-\beta}}
\left(\int_0^{2\pi}u^{r_{k-1}}d\theta\right)^{\frac{2}{s}}.
\end{aligned}
\end{equation}
Combining  this estimate  with \eqref{3.24}, we obtain
\begin{equation}\label{3.26}
\frac{d}{dt}\int_0^{2\pi}
\frac{\varphi}{m^{\frac{1}{\alpha}}}u^{r_k}d\theta
\leq
-\alpha\int_0^{2\pi}(v_k)_{\theta}^2d\theta
+\tilde c_{15}r_k^{\frac{1}{1-\beta}}
\left(\int_0^{2\pi}\frac{\varphi}{m^{\frac{1}{\alpha}}}u^{r_{k-1}}d\theta\right)^{\frac{2}{s}}.
\end{equation}

We note that $r_{k-1}\geq r_0>-q$, which implies that
\begin{equation*}
   2<\frac{2r_k}{q+r_k}=2+\frac{s(-q)}{r_{k-1}}<2+s<4.
\end{equation*}
Hence, by H\"older's inequality, we obtain
\begin{equation}\label{3.27}
\left(\int_0^{2\pi}\frac{\varphi}{m^{\frac{1}{\alpha}}}u^{r_k}d\theta
\right)^{\frac{q+r_k}{r_k}}
\leq
\left(\max_{S^1}\frac{\varphi}{m^{\frac{1}{\alpha}}}\right)^{\frac{q+r_k}{r_k}}
(2\pi)^{\frac{q+r_k}{r_k}-\frac{1}{2}}\|v_k\|_4^2
\leq
\tilde c_{16}\|v_k\|_4^2.
\end{equation}
Combining \eqref{3.27} and \eqref{3.25}, and then applying Young's inequality, we obtain
\begin{equation}\label{3.28}
\begin{aligned}
\left(\int_0^{2\pi}\frac{\varphi}{m^{\frac{1}{\alpha}}}u^{r_k}d\theta
\right)^{\frac{q+r_k}{r_k}}
&\leq
\tilde c_{16}\tilde c_{13}\|(v_k)_\theta\|_2^{2\beta}\|v_k\|_s^{2(1-\beta)}
+\tilde c_{16}\tilde c_{14}\|v_k\|_s^2
\\
&\leq
\tilde c_{17}\int_0^{2\pi}(v_k)_{\theta}^2d\theta
+\tilde c_{18}\left(\int_0^{2\pi}\frac{\varphi}
{m^{\frac{1}{\alpha}}}u^{r_{k-1}}d\theta\right)^{\frac{2}{s}}.
\end{aligned}
\end{equation}
Combining \eqref{3.26} and \eqref{3.28}, we can obtain the iteration inequality
\begin{equation}\label{3.29}
\frac{d}{dt}\int_0^{2\pi}
\frac{\varphi}{m^{\frac{1}{\alpha}}}u^{r_k}d\theta
+\frac{\alpha}{\tilde c_{17}}\left(\int_0^{2\pi}\frac{\varphi}
{m^{\frac{1}{\alpha}}}u^{r_k}d\theta\right)^{\frac{q+r_k}{r_k}}
\leq
\tilde c_{19}r_k^{\frac{1}{1-\beta}}
\left(\int_0^{2\pi}\frac{\varphi}{m^{\frac{1}{\alpha}}}u^{r_{k-1}}d\theta\right)^{\frac{2}{s}}.
\end{equation}

For any fixed $S\geq0$, we let
\begin{equation*}
  Y_k(S):=\max_{0\leq t\leq S}
  \int_0^{2\pi}\frac{\varphi}{m^{\frac{1}{\alpha}}}u^{r_k}d\theta.
\end{equation*}
From \eqref{3.29} and the comparison principle, we obtain
\begin{equation}\label{3.30}
\int_0^{2\pi}\frac{\varphi}{m^{\frac{1}{\alpha}}}u^{r_k}(\theta,t)d\theta
\leq
\max\left\{Y_k(0),\left(\frac{\tilde c_{17}\tilde c_{19}}{\alpha}r_k^{\frac{1}{1-\beta}}
Y_{k-1}^{\frac{2}{s}}(S)\right)^{\frac{r_k}{q+r_k}}\right\}.
\end{equation}
Using \eqref{3.23} and
\begin{equation*}
1<\frac{r_k}{q+r_k}\leq\frac{r_0}{q+r_0},
\quad
\frac{2}{s}\frac{r_k}{q+r_k}=\frac{r_k}{r_{k-1}},
\quad
\forall k.
\end{equation*}
So there exists a constant $\tilde c_{20}$ independent of $k$ such that
\begin{equation}\label{3.31}
Y_k(S)\leq
\max\left\{Y_k(0),\tilde c_{20}\tilde b^kY_{k-1}^{\frac{r_k}{r_{k-1}}}(S)\right\},
\quad
S>0,
\end{equation}
where
\begin{equation*}
\tilde b=\left(\frac{2}{s}\right)^{\frac{r_0}{(1-\beta)(q+r_0)}}.
\end{equation*}

Without loss of generality, we may assume that $\widetilde{c}_{20}\geq 1$.
Since $r_k\geq r_0$, we have
\begin{equation*}
  Y_k^{\frac{1}{r_k}}(0)
\leq
\|u(\cdot,0)\|_{\infty}\max
\left\{1,\left(\int_0^{2\pi}\frac{\varphi}{m^{\frac{1}{\alpha}}}d\theta\right)
^{\frac{1}{r_0}}\right\}.
\end{equation*}
It follows from the above estimate and \eqref{3.22} that there exists a constant $B\geq 1$, independent of both $k$ and $S$, such that
\begin{equation*}
  Y_k^{\frac{1}{r_k}}(0)\leq B,
\quad
Y_0^{\frac{1}{r_0}}(S)\leq B,
\quad
\forall
 k\geq 0,\quad S>0.
\end{equation*}
Let
\begin{equation*}
  Z_k(S):=\max\left\{B^{r_k},Y_k(S)\right\}.
\end{equation*}
It follows from \eqref{3.31} that
\begin{equation*}
  Z_k(S)\leq \widetilde{c}_{20}\widetilde{b}^kZ_{k-1}(S)^{\frac{r_k}{r_{k-1}}},
\quad
\forall\, k\geq 1.
\end{equation*}
Since $Z_0(S)=B^{r_0}$, by following the final iteration argument in the proof of \cite[Lemma A.1]{30}, we obtain $Y_k^{\frac{1}{r_k}}(S)\leq Z_k^{\frac{1}{r_k}}(S)\leq \widetilde{c}_{21}$, and hence we conclude that $\sup_{0\leq t\leq S}\|u(\cdot,t)\|_{\infty}\leq \widetilde{c}_{21}$, where $\widetilde{c}_{21}$ is a constant independent of both $k$ and $S$.
Finally, since the time $S>0$ is arbitrary and $u=m\omega$, we obtain
\begin{equation*}
\sup_{S^1\times[0,\infty)}\omega
\leq
\frac{\tilde c_{21}}{\min_{S^1}m}
:=M_8.
\end{equation*}
\end{proof}

\section{The convergence of global flow}

After the upper bound of $\omega$ is established, we prove the convergence of flow.
The idea is originally from Sinestrari's work~\cite{29} and has been used in \cite{34}, that is, to compare the radius of curvature with its averaged integral.
A key observation is that the equation for $\omega = \kappa_{\sigma}^{-\alpha}$ is a porous medium type equation, and its solution has an interior H\"older estimate.

\begin{lemma}\label{17}
Assume that the solution exists globally, and let $\kappa$ be the curvature function of the evolving curve corresponding to the ALP flow \eqref{1.9}.
Let $\kappa_{\sigma}=\varphi\kappa$ and $\rho_{\sigma}=\kappa_{\sigma}^{-1}$.
Then there exist $\delta\in(0,1)$ and $r,c_0>0$ such that the $C^{\delta}$ norm of $\rho_{\sigma}$ in  $(\theta_0-r,\theta_0+r)\times(t_0-r,t_0+r)$ is less than $c_0$ for all $\theta_0\in S^1$ and $t_0\geq 1$.
\end{lemma}

\begin{proof}
By Lemma~\ref{12} and Lemma~\ref{16}, we may choose a constant $U>0$,  such that
\begin{equation*}
  0<u\leq U,
\end{equation*}
and
\begin{equation*}
  0<\lambda(t)\leq\frac{U}{\min_{S^1}m}.
\end{equation*}

For $\alpha \geq 1$, Lemma~\ref{9}, Lemma~\ref{10} and the upper bound on $u$ give a uniform bound for $|u_{\theta}|$.
We establish the corresponding estimate when $0<\alpha<1$. Define
\begin{equation*}
  H=u_\theta^2-Ku,
\end{equation*}
where $K=\frac{2U}{\min_{S^1}m}\max_{S^1}(m+m_{\theta\theta})+\frac{4\alpha U}{1-\alpha}+2$.

We compute the evolution of $H$ to obtain
\begin{equation*}
  H_{\theta}=2u_{\theta}u_{\theta\theta}-Ku_{\theta},
\end{equation*}
and
\begin{equation*}
  H_{\theta\theta}=2u_{\theta\theta}^2+2u_{\theta}u_{\theta\theta\theta}-Ku_{\theta\theta}.
\end{equation*}
Then we have
\begin{equation*}
\begin{aligned}
   H_t
  &=
  \frac{\alpha m^{\frac{1}{\alpha}}u^{1-\frac{1}{\alpha}}}{\varphi}
 \Big\{H_{\theta\theta}+2u_{\theta}^2-2(m_{\theta}+m_{\theta\theta\theta})\lambda u_{\theta}
 -2u_{\theta\theta}^2+Ku_{\theta\theta}
 \\
 &\quad
 +\left[2\left(\frac{m_{\theta}}{\alpha m}-\frac{\varphi_\theta}{\varphi}
 +\left(1-\frac{1}{\alpha}\right)\frac{u_{\theta}}{u}\right)u_{\theta}-K\right]
 \left[u_{\theta\theta}+u-(m+m_{\theta\theta})\lambda\right]\Big\}.
 \end{aligned}
\end{equation*}
Fix any $t>0$, and let $(\theta_*,t_*)$ be a maximum point of $H$ on $S^1\times[0,t]$.
If $t_*=0$, then
\begin{equation*}
  H(\theta_*,t_*)\leq\max_{S^1}u_{\theta}^2(\cdot,0).
\end{equation*}
If $t_*>0$, then we have
\begin{equation*}
  0=H_{\theta}=u_{\theta}(2u_{\theta\theta}-K).
\end{equation*}
If $u_\theta(\theta_*,t_*)=0$, then $H(\theta_*,t_*)=-Ku(\theta_*,t_*)<0$.
If $u_{\theta}(\theta_*,t_*)\neq0$, then  $u_{\theta\theta}=\frac{K}{2}$.
Consequently,
\begin{equation*}
\begin{aligned}
   H_t
  &=
  \frac{\alpha m^{\frac{1}{\alpha}}u^{1-\frac{1}{\alpha}}}{\varphi}
 \Big\{H_{\theta\theta}+2u_{\theta}^2-2(m_{\theta}+m_{\theta\theta\theta})\lambda u_{\theta}
 \\
 &\quad
 +\left[2\left(\frac{m_{\theta}}{\alpha m}-\frac{\varphi_\theta}{\varphi}
 +\left(1-\frac{1}{\alpha}\right)\frac{u_{\theta}}{u}\right)u_{\theta}-K\right]
 \left[u_{\theta\theta}+u-(m+m_{\theta\theta})\lambda\right]\Big\}
 \\
 &=\frac{\alpha m^{\frac{1}{\alpha}}u^{1-\frac{1}{\alpha}}}{\varphi}
 \Big\{H_{\theta\theta}+\left[2+2\left(1-\frac{1}{\alpha}\right)
 \frac{u+\frac{K}{2}-(m+m_{\theta\theta})\lambda}{u}\right]u_{\theta}^2
 \\
 &\quad
 +2\left[\left(\frac{m_{\theta}}{\alpha m}-\frac{\varphi_{\theta}}{\varphi}\right)
 \left(u+\frac{K}{2}-(m+m_{\theta\theta})\lambda\right)
 -(m_{\theta}+m_{\theta\theta\theta})\lambda\right]u_{\theta}
 \\
 &\quad
 -K\left(u+\frac{K}{2}-(m+m_{\theta\theta})\lambda\right)\Big\}.
 \end{aligned}
\end{equation*}
Therefore, at $(\theta_*,t_*)$, it follows from the definition of $K$ that
\begin{equation*}
  \begin{aligned}
 0&\leq
 -2u_{\theta}^2+2C|u_{\theta}|-K\left(u+\frac K2-(m+m_{\theta\theta})\lambda\right)
 \\
 &\leq
 -2u_{\theta}^2+2C|u_{\theta}|.
\end{aligned}
\end{equation*}
Thus $|u_\theta(\theta_*,t_*)|\leq C$.
From the above, we obtain
\begin{equation*}
  \sup_{S^1\times[0,t]}u_{\theta}^2
 \leq
 KU+\max\left\{\max_{S^1}u_{\theta}^2(\cdot,0),C^2\right\}.
\end{equation*}
Since $t>0$ is arbitrary, the same estimate holds on $S^1\times[0,\infty)$.
Therefore, for any $\alpha>0$, we obtain
\begin{equation}\label{4.1}
 \sup_{S^1\times[0,\infty)}|u_{\theta}|\leq C.
\end{equation}

The radius of  anisotropic curvature $\rho_{\sigma}=\kappa_{\sigma}^{-1}(\theta,t)$ satisfies the equation
\begin{equation*}
  (\rho_{\sigma}^{\alpha})_{\theta}
 =\omega_{\theta}
 =\frac{u_\theta}{m}-\frac{m_{\theta}u}{m^2},
\end{equation*}
and
\begin{equation*}
  \sup_{S^1\times[0,\infty)}|(\rho_{\sigma}^{\alpha})_{\theta}|\leq C.
\end{equation*}

When $0<\alpha\leq1$, the map $z\mapsto z^{\frac{1}{\alpha}}$ satisfies the Lipschitz condition on $\rho_{\sigma}^{\alpha}$.
When $\alpha>1$, we use
\begin{equation*}
  |x^{\frac{1}{\alpha}}-y^{\frac{1}{\alpha}}|\leq |x-y|^{\frac{1}{\alpha}},
 \quad x,y\geq0.
\end{equation*}
For any $\theta_1,\theta_2\in S^1$ and $t\geq0$, we have
\begin{equation}\label{4.2}
 |\rho_{\sigma}(\theta_2,t)-\rho_{\sigma}(\theta_1,t)|
 \leq
 \begin{cases}
 C|\theta_2-\theta_1|,
 & 0<\alpha\leq1,
 \\
 C|\theta_2-\theta_1|^{\frac{1}{\alpha}},
 & \alpha>1.
 \end{cases}
\end{equation}

The evolution equation \eqref{2.6} is equivalent to
\begin{equation*}
  \varphi(\rho_{\sigma})_t=u_{\theta\theta}+u-(m+m_{\theta\theta})\lambda.
\end{equation*}
For $\theta\in S^1$ and $0<\varepsilon\leq1$, we obtain
\begin{equation}\label{4.3}
 \left|\rho_{\sigma}(\theta,t)-
 \frac{\displaystyle\int_{\theta-\varepsilon}^{\theta+\varepsilon}
 \varphi(\xi)\rho_{\sigma}(\xi,t)d\xi}
 {\displaystyle\int_{\theta-\varepsilon}^{\theta+\varepsilon}\varphi(\xi)d\xi}\right|
 \leq
 \frac{\displaystyle\int_{\theta-\varepsilon}^{\theta+\varepsilon}\varphi(\xi)
       |\rho_{\sigma}(\theta,t)-\rho_{\sigma}(\xi,t)|d\xi}
 {\displaystyle\int_{\theta-\varepsilon}^{\theta+\varepsilon}\varphi(\xi)d\xi}
\leq
 \begin{cases}
 C\varepsilon,&0<\alpha\leq1,\\
 C\varepsilon^{\frac{1}{\alpha}},&\alpha>1.
 \end{cases}
\end{equation}
Then
\begin{equation}\label{4.4}
\begin{aligned}
 \left|\frac{d}{dt}\left(
 \frac{\displaystyle\int_{\theta-\varepsilon}^{\theta+\varepsilon}
       \varphi(\xi)\rho_\sigma(\xi,t)d\xi}
      {\displaystyle\int_{\theta-\varepsilon}^{\theta+\varepsilon}
      \varphi(\xi)d\xi}\right)\right|
 &=
 \left|\frac{u_\theta(\theta+\varepsilon,t)-u_\theta(\theta-\varepsilon,t)
 +\displaystyle\int_{\theta-\varepsilon}^{\theta+\varepsilon}
 \left[u(\xi,t)-(m(\xi)+m_{\theta\theta}(\xi))\lambda(t)\right]d\xi}
 {\displaystyle\int_{\theta-\varepsilon}^{\theta+\varepsilon}\varphi(\xi)d\xi}\right|
 \\
 &\leq
 \frac{C}{\varepsilon \min_{S^1}\varphi}
 +\frac{(1+\frac{\max_{S^1}(m+m_{\theta\theta})}{\min_{S^1}m})U}{\min_{S^1}\varphi}
 \leq
 C(\varepsilon^{-1}+1).
\end{aligned}
\end{equation}

Let $0\leq t_1<t_2$, we obtain
\begin{equation*}
  \begin{aligned}
 |\rho_\sigma(\theta,t_2)-\rho_\sigma(\theta,t_1)|
 &\leq
 \left|\rho_{\sigma}(\theta,t_2)-
 \frac{\displaystyle\int_{\theta-\varepsilon}^{\theta+\varepsilon}
 \varphi(\xi)\rho_{\sigma}(\xi,t_2)d\xi}
 {\displaystyle\int_{\theta-\varepsilon}^{\theta+\varepsilon}\varphi(\xi)d\xi}\right|
 +\displaystyle\int_{t_1}^{t_2}
 \left|\frac{d}{dt}\left(\frac{\displaystyle\int_{\theta-\varepsilon}^{\theta+\varepsilon}
 \varphi(\xi)\rho_{\sigma}(\xi,t)d\xi}
 {\displaystyle\int_{\theta-\varepsilon}^{\theta+\varepsilon}\varphi(\xi)d\xi}\right)\right|dt
 \\
 &+
 \left|\frac{\displaystyle\int_{\theta-\varepsilon}^{\theta+\varepsilon}
 \varphi(\xi)\rho_{\sigma}(\xi,t_1)d\xi}
 {\displaystyle\int_{\theta-\varepsilon}^{\theta+\varepsilon}\varphi(\xi)d\xi}
 -\rho_{\sigma}(\theta,t_1)\right|
 \\
 &\leq
 \begin{cases}
 C\varepsilon+C|t_2-t_1|(\varepsilon^{-1}+1),&0<\alpha\leq1,
 \\
 C\varepsilon^{\frac{1}{\alpha}}+C|t_2-t_1|(\varepsilon^{-1}+1),&\alpha>1.
 \end{cases}.
\end{aligned}
\end{equation*}
For $0<|t_2-t_1|\leq1$, choose
\begin{equation*}
  \varepsilon=
 \begin{cases}
 |t_2-t_1|^{\frac{1}{2}},&0<\alpha\leq1,\\
 |t_2-t_1|^{\frac{\alpha}{\alpha+1}},&\alpha>1.
 \end{cases}
\end{equation*}
Then
\begin{equation*}
  |\rho_{\sigma}(\theta,t_2)-\rho_{\sigma}(\theta,t_1)|
 \leq
 \begin{cases}
 C|t_2-t_1|^{\frac{1}{2}},&0<\alpha\leq1,\\
 C|t_2-t_1|^{\frac{1}{\alpha+1}},&\alpha>1.
 \end{cases}
\end{equation*}
For $|t_2-t_1|\geq1$, from the uniform upper bound of $\rho_{\sigma}$ it follows that
\begin{equation*}
  \begin{aligned}
 |\rho_{\sigma}(\theta,t_2)-\rho_{\sigma}(\theta,t_1)|
 \leq\left(\frac{U}{\min_{S^1}m}\right)^{\frac{1}{\alpha}}
 \leq\left(\frac{U}{\min_{S^1}m}\right)^{\frac{1}{\alpha}}|t_2-t_1|^{\delta}.
\end{aligned}
\end{equation*}
Therefore
\begin{equation}\label{4.5}
 |\rho_{\sigma}(\theta,t_2)-\rho_{\sigma}(\theta,t_1)|\leq C|t_2-t_1|^{\delta}
 \quad\text{for all }t_1,t_2\geq0.
\end{equation}

Combining \eqref{4.2} and \eqref{4.5} with the uniform upper bound for $\rho_\sigma$, we obtain the desired $C^{\delta}$ estimate on $(\theta_0-r,\theta_0+r)\times(t_0-r,t_0+r)$,
with $r=1/4$ and a constant $c_0$ independent of $\theta_0\in S^1$ and $t_0\geq1$.
\end{proof}

Next, we need a version of Jensen's inequality, which is from~\cite{29}.

\begin{lemma}\label{18}
Let $f:D\rightarrow[0,\infty)$ be an integrable function satisfying $\frac{1}{\mu(D)}\int_D fd\mu=1$.
Then, for every $\alpha>0$ there exists a constant $\gamma_{\alpha}>0$ such that
\begin{equation*}
  \frac{1}{\mu(D)}\int_D f^{\alpha+1}d\mu
   \geq
   1+\frac{\gamma_{\alpha}}{\mu(D)}\int_D\bigl(\min\{f,2\}-1\bigr)^2d\mu.
\end{equation*}
\end{lemma}

\begin{lemma}\label{19}
If the ALP flow \eqref{1.9} exists for all time, and let
$\bar\rho_{\sigma}=\frac{L_{\sigma}(0)}{2|W_{\sigma}|}$.
Then we have
\begin{equation*}
  \lim_{t\to\infty}\max_{\theta\in S^1}
  \left|\rho_{\sigma}(\theta,t)-\bar\rho_{\sigma}\right|=0.
\end{equation*}
\end{lemma}

\begin{proof}
We observe that for any $\xi>0$, there exist constants $k_1,k_2>0$ such that
\begin{equation}\label{4.3*}
  k_1
 \leq \int_{\gamma}\sigma\rho_{\sigma}^{\xi-1}ds
  =\int_0^{2\pi}\sigma\varphi\rho_{\sigma}^{\xi}d\theta
  \leq k_2,
   \quad
 \forall t\geq0.
\end{equation}
The upper bound follows from the boundedness of $\omega=\rho_{\sigma}^{\alpha}$.
The lower bound on $\int_0^{2\pi} \sigma\varphi\rho_{\sigma}^{\xi} d\theta$ in the case $\xi \geq 1$ is a consequence of the inequalities
\begin{equation*}
L_{\sigma}(0)
=\int_0^{2\pi}\sigma\varphi\rho_{\sigma}d\theta
\leq
\left(\int_0^{2\pi}\sigma\varphi\rho_{\sigma}^{\xi}d\theta\right)^{\frac{1}{\xi}}
(2|W_\sigma|)^{1-\frac{1}{\xi}}.
\end{equation*}
For $0<\xi<1$, the lower bound on $\int_{\gamma} \sigma\rho_{\sigma}^{\xi-1} ds$ can be deduced from the inequalities
\begin{equation*}
\int_{\gamma}\sigma\rho_{\sigma}^{\xi-1}ds
\geq
(\max\rho_{\sigma})^{\xi-1}\int_{\gamma}\sigma ds
=(\max\rho_{\sigma})^{\xi-1}L_{\sigma}(0)>0.
\end{equation*}

Next, we estimate the growth of $A(t)$ in terms of the oscillation of $\rho_{\sigma}$.
We find, using \eqref{4.3*} and Lemma~\ref{18}, and denoting by $C$ any positive constant independent of $t$,
\begin{equation}\label{4.4*}
\begin{aligned}
 \frac{dA}{dt}
 &=\int_0^{2\pi} m\varphi\rho_{\sigma}^{\alpha+1}d\theta
   -\frac{\int_0^{2\pi}m\varphi\rho_{\sigma}d\theta}{\int_0^{2\pi}m\varphi d\theta}
   \int_0^{2\pi} m\varphi\rho_{\sigma}^{\alpha}d\theta
   \\
   &=
   \frac{1}{2\int_0^{2\pi}m\varphi d\theta}
  \int_0^{2\pi}\int_0^{2\pi}m(\theta)\varphi(\theta)m(\eta)\varphi(\eta)
\bigl(\rho_{\sigma}(\theta)-\rho_{\sigma}(\eta)\bigr)
\bigl(\rho_{\sigma}^{\alpha}(\theta)-\rho_{\sigma}^{\alpha}(\eta)\bigr)d\eta d\theta
 \\
 &\geq
 \frac{2|W_{\sigma}|\left(\min_{S^1}\frac{m}{\sigma}\right)^2}
 {\int_0^{2\pi}m\varphi d\theta}
 \left(\int_0^{2\pi}\sigma\varphi\rho_{\sigma}^{\alpha+1}d\theta
 -\bar\rho_{\sigma}\int_0^{2\pi}\sigma\varphi\rho_{\sigma}^{\alpha}d\theta\right)
 \\
 &\geq
  \frac{2|W_{\sigma}|\left(\min_{S^1}\frac{m}{\sigma}\right)^2}
 {\int_0^{2\pi}m\varphi d\theta}\bar\rho_{\sigma}\int_0^{2\pi}\sigma\varphi\rho_{\sigma}^{\alpha}d\theta
  \left[\left(\frac{\int_0^{2\pi}\sigma\varphi\rho_{\sigma}^{\alpha+1}d\theta}
  {2|W_{\sigma}|\bar\rho_{\sigma}^{\alpha+1}}\right)^{\frac{1}{{\alpha+1}}}-1\right]
  \\
  &\geq
C\left[\left(1+\frac{\gamma_{\alpha}}{2|W_{\sigma}|}\int_0^{2\pi}
\left(\min\left\{\frac{\rho_{\sigma}}{\bar\rho_{\sigma}},2\right\}-1\right)^2\sigma
\varphi d\theta\right)^{\frac{1}{\alpha+1}}-1\right].
\end{aligned}
\end{equation}

Let us now fix any $\epsilon>0$.
The H\"older estimate on $\rho_{\sigma}$ implies that if
$|\rho_{\sigma}-\bar{\rho}_{\sigma}|\geq \epsilon$ at a certain $(\theta_0,t_0)$,
then it remains larger than $\frac{\epsilon}{2}$ on a space-time neighbourhood of
$(\theta_0,t_0)$ of radius $r$ for a uniform $r(\epsilon)>0$.
On this neighbourhood we have
\begin{equation*}
  \left(\min\left\{\frac{\rho_{\sigma}}{\bar\rho_{\sigma}},2\right\}-1\right)^2
  \geq
  \min\left\{\frac{\epsilon^2}{4\bar\rho_{\sigma}^2},1\right\}.
\end{equation*}
Note that $\bar{\rho}_{\sigma}$ is independent of time.
We obtain
\begin{equation*}
  \frac{dA}{dt}\geq C(\epsilon),
  \quad
   t\in(t_0-r,t_0+r).
\end{equation*}
Such a property cannot hold for $t_0$ arbitrarily large;
otherwise, there would exist infinitely many pairwise disjoint time intervals of length $2r$ on each of which  $\frac{dA}{dt}\geq C(\epsilon)>0$.
This contradicts the boundedness of $A(t)$ from above.
We conclude that $\max_{\theta\in S^1}|\rho_{\sigma}-\bar{\rho}_{\sigma}|<\epsilon$ for large enough $t$.
Since $\epsilon$ could be taken arbitrarily, this proves the lemma.
\end{proof}

\begin{proof}[Proof of Theorem~\ref{thm1}]
The result in Lemma~\ref{19} implies that $\rho_{\sigma}=\kappa_{\sigma}^{-1}$ remains bounded away from zero and so the equation of $\omega=\kappa_{\sigma}^{-\alpha}$ is uniformly parabolic.
Then using Bernstein type estimates (see Lemma~2.14 of~\cite{14} for reference), we can show that all derivatives of $\rho_{\sigma}$ are also bounded on $[0,\infty)$.
Thus, for any given sequence $\{t_j\}_{j=1}^{\infty}\to\infty$, we could use the
Arzel\`a--Ascoli theorem to show that there exists a subsequence $\{t_{j_k}\}_{k=1}^{\infty}
\to\infty$ along which $\{\rho_{\sigma}(\cdot,t_{j_k})\}_{k=1}^{\infty}$ converges to a limit function $\rho_{\sigma}^*$.
Then we use Lemma~\ref{19} again and could deduce that $\rho_{\sigma}^*$ is a positive constant, or equivalently, the anisotropic curvature $\kappa_{\sigma}$ converges to a positive constant, say, $\kappa_{\sigma}^*$.
This means that the curvature function $\kappa$ converges to the curvature of a homothety of the boundary of Wulff shape $W_{\sigma}$.

For the ALP flow \eqref{1.9}, we could use $L_{\sigma}(t)\equiv L_{\sigma}(0)$ to obtain
$\kappa_{\sigma}^*=\frac{2|W_{\sigma}|}{L_{\sigma}(0)}$.
Here, $|W_{\sigma}|$ denotes the area enclosed by the Wulff shape $W_{\sigma}$.
\end{proof}

\section{Some flows with global existence}

In this section, we give certain sufficient condition on $\gamma_0$ so that under the flow \eqref{1.9}, the convex solution $\gamma(\cdot,t)$ exists for all time $t \in [0,\infty)$.

\begin{lemma}\label{20}
Suppose that the initial smooth closed convex curve $\gamma_0$ satisfies the condition
\begin{equation}\label{5.1}
\int_0^{2\pi}m^2(\rho_{\sigma}^{\alpha}(\cdot,0))_{\theta}^2d\theta
+\psi \bar\rho_{\sigma}^{2\alpha-2}\bigl(\bar\rho_{\sigma}^2|W_{\sigma}|-A(0)\bigr)
<
\frac{4(1-2^{-\alpha})^2\bar\rho_{\sigma}^{2\alpha}}{\int_0^{2\pi}m^{-2}d\theta},
\end{equation}
where $\bar\rho_{\sigma}=\frac{L_{\sigma}(0)}{2|W_{\sigma}|}$ and $\psi=\frac{\alpha^2}{2}4^{|\alpha-1|}
\left(\max_{S^1}\frac{m+m_{\theta\theta}}{\varphi}\right)^2$.
Then the solution $\gamma(\cdot,t)$ of the flow \eqref{1.9} is defined on $S^{1}\times[0,\infty)$.
\end{lemma}

\begin{proof}
The definition of $\bar\rho_{\sigma}$ implies that $\min_{S^1}\rho_{\sigma}\leq \bar\rho_{\sigma}\leq\max_{S^1}\rho_{\sigma}$.
By the Cauchy--Schwarz inequality, we obtain
\begin{equation}\label{5.2}
\begin{aligned}
\left(\rho_{\sigma}^{\alpha}(\theta,0)-\bar\rho_{\sigma}^{\alpha}\right)^2
&\leq
\left(\max_{S^1\times\{0\}}\rho_{\sigma}^{\alpha}-\min_{S^1\times\{0\}}
\rho_{\sigma}^{\alpha}\right)^2
\\
&\leq
\frac{1}{4}\left(\int_0^{2\pi}|(\rho_{\sigma}^{\alpha}(\cdot,0))_{\theta}|d\theta\right)^2
\\
&\leq
\frac{1}{4}\int_0^{2\pi}m^{-2}d\theta
\int_0^{2\pi}m^2(\rho_{\sigma}^{\alpha}(\cdot,0))_{\theta}^2d\theta
\\
&<
(1-2^{-\alpha})^2\bar\rho_{\sigma}^{2\alpha}.
\end{aligned}
\end{equation}
Using the inequality $1-2^{-\alpha}\leq 2^{\alpha}-1$, we obtain
\begin{equation*}
   \frac{\bar\rho_{\sigma}}{2}<\rho_{\sigma}(\theta,0)<2\bar\rho_{\sigma}.
\end{equation*}

Suppose, for contradiction, that $t_1\in(0,T)$ is the first time at which
\begin{equation*}
  \min_{\theta\in S^1}\rho_\sigma(\theta,t_1)=\frac{\bar\rho_{\sigma}}{2}
\quad\text{or}\quad
\max_{\theta\in S^1}\rho_\sigma(\theta,t_1)=2\bar\rho_{\sigma}.
\end{equation*}
By the definition of $t_1$, we have
\begin{equation}\label{5.3}
  \frac{\bar\rho_{\sigma}}{2} \leq \rho_{\sigma}(\theta,t)\leq2\bar\rho_{\sigma},
  \quad
  (\theta,t)\in S^1\times[0,t_1],
\end{equation}
and
\begin{equation*}
  \frac{\bar\rho_{\sigma}}{2}\leq\lambda^{\frac{1}{\alpha}}(t)\leq2\bar\rho_{\sigma},
  \quad
  t\in [0,t_1].
\end{equation*}
By the mean value theorem,
\begin{equation*}
|\rho_{\sigma}^{\alpha}-\lambda|
\leq
\alpha2^{|\alpha-1|}\bar\rho_{\sigma}^{\alpha-1}|\rho_{\sigma}-\lambda^{\frac{1}{\alpha}}|.
\end{equation*}
Combining these estimates, we obtain
\begin{equation}\label{5.4}
\begin{aligned}
\int_0^{2\pi}m\varphi(\rho_{\sigma}^{\alpha}-\lambda)^2d\theta
&\leq
\alpha2^{|\alpha-1|}\bar\rho_{\sigma}^{\alpha-1}
\int_0^{2\pi}m\varphi(\rho_{\sigma}
-\lambda^{\frac{1}{\alpha}})(\rho_{\sigma}^{\alpha}-\lambda)d\theta
\\
&=
\alpha2^{|\alpha-1|}\bar\rho_{\sigma}^{\alpha-1}
\int_0^{2\pi}m\varphi\rho_{\sigma}(\rho_{\sigma}^{\alpha}-\lambda)d\theta
\\
&=
\alpha2^{|\alpha-1|}\bar\rho_{\sigma}^{\alpha-1}A'(t),
\end{aligned}
\end{equation}
where the first equality follows from
$\int_0^{2\pi}m\varphi(\rho_{\sigma}^{\alpha}-\lambda)d\theta=0$.

Equation \eqref{2.6} implies that
\begin{equation*}
(\rho_{\sigma}^{\alpha})_t
=
\frac{\alpha\rho_{\sigma}^{\alpha-1}}{m\varphi}
\left[\bigl(m^2(\rho_{\sigma}^{\alpha})_{\theta}\bigr)_{\theta}
+m(m+m_{\theta\theta})(\rho_{\sigma}^{\alpha}-\lambda)\right].
\end{equation*}
Combining this with \eqref{5.4}, we obtain
\begin{equation}\label{5.5}
\begin{aligned}
\frac{d}{dt}\int_0^{2\pi}m^2\bigl((\rho_{\sigma}^{\alpha})_{\theta}\bigr)^2d\theta
&=
-2\int_0^{2\pi}\bigl(m^2(\rho_{\sigma}^{\alpha})_{\theta}\bigr)_{\theta}
(\rho_{\sigma}^{\alpha})_td\theta
\\
&=
-2\alpha\int_0^{2\pi}\frac{\rho_{\sigma}^{\alpha-1}}{\varphi}
\left(\frac{\bigl(m^2(\rho_{\sigma}^{\alpha})_{\theta}\bigr)_{\theta}^2}{m}
+(m+m_{\theta\theta})\bigl(m^2(\rho_{\sigma}^{\alpha})_{\theta}\bigr)_{\theta}
(\rho_{\sigma}^{\alpha}-\lambda)\right)d\theta
\\
&\leq
\frac{\alpha}{2}\int_0^{2\pi}\frac{m(m+m_{\theta\theta})^2}{\varphi}
\rho_{\sigma}^{\alpha-1}(\rho_\sigma^\alpha-\lambda)^2d\theta
\\
&\leq
\frac{\alpha}{2}2^{|\alpha-1|}\bar\rho_{\sigma}^{\alpha-1}
\left(\max_{S^1}\frac{m+m_{\theta\theta}}{\varphi}\right)^2
\int_0^{2\pi}m\varphi(\rho_\sigma^\alpha-\lambda)^2d\theta
\\
&\leq \psi \bar\rho_{\sigma}^{2\alpha-2}A'(t).
\end{aligned}
\end{equation}
Integration yields
\begin{equation*}
\begin{aligned}
\int_0^{2\pi}m^2(\rho_{\sigma}^{\alpha})_{\theta}^2d\theta
&\leq
\int_0^{2\pi}m^2\bigl((\rho_{\sigma}^\alpha(\cdot,0))_{\theta}\bigr)^2d\theta
+\psi \bar\rho_{\sigma}^{2\alpha-2}\bigl(A(t)-A(0)\bigr)
\\
&\leq
\int_0^{2\pi}m^2\bigl((\rho_{\sigma}^\alpha(\cdot,0))_{\theta}\bigr)^2d\theta
+\psi \bar\rho_{\sigma}^{2\alpha-2}\bigl(\bar\rho_{\sigma}^2|W_{\sigma}|-A(0)\bigr).
\end{aligned}
\end{equation*}
Similarly to \eqref{5.2}, we obtain
\begin{equation*}
\left|\rho_{\sigma}^{\alpha}(\theta,t)-\bar\rho_{\sigma}^{\alpha}\right|<(1-2^{-\alpha})
\bar\rho_{\sigma}^{\alpha},
\quad
(\theta,t)\in S^1\times[0,t_1].
\end{equation*}
This estimate gives $\frac{\bar\rho_{\sigma}}{2}<\rho_{\sigma}(\theta,t_1)<2\bar\rho_{\sigma}$,
contradicting the definition of $t_1$.
Therefore, $T=\infty$.
\end{proof}

\begin{Example}
Let $\alpha=1$, $\sigma(\theta)=1+\frac{1}{30}\cos 4\theta$, $m(\theta)=1+\frac{1}{10}
\cos2\theta$, and let $\gamma_0$ be a convex curve with support function $h_0(\theta)=1-\frac{1}{40}\cos 2\theta+\frac{1}{30}\cos 4\theta+\frac{1}{1400}\cos6\theta$.
Its radius of anisotropic curvature is
\begin{equation*}
  \rho_{\sigma}(\theta,0)
=\frac{h_0(\theta)+h_{0,\theta\theta}(\theta)}{\varphi(\theta)}
=1+\frac{1}{10}\cos2\theta.
\end{equation*}

A direct calculation gives
\begin{equation*}
  \bar\rho_{\sigma}=1,
\quad
\bar\rho_{\sigma}^2|W_{\sigma}|-A(0)=\frac{53\pi}{56000},
\end{equation*}
and
\begin{equation*}
  \int_0^{2\pi}m^2(\rho_{\sigma}^{\alpha}(\cdot,0))_{\theta}^2d\theta=\frac{401\pi}{10000},
\quad
\psi=\frac{169}{50},
\quad
\int_0^{2\pi}m^{-2}(\theta)d\theta=2\pi\left(\frac{99}{100}\right)^{-\frac{3}{2}}.
\end{equation*}
A direct calculation yields that \eqref{5.1} holds.
By Lemma 5.1, the flow is defined on $S^1\times[0,\infty)$.
\end{Example}

\section{Finite-time curvature blow-up}

This section applies the method in \cite{31} to discuss curvature blow-up in the anisotropic case.

\begin{lemma}\label{blowup}
Let $\gamma_0\subset\mathbb R^2$ be a smooth  convex closed curve.
Consider the ALP flow \eqref{1.9} with $\alpha=1$ and initial curve $\gamma_0$.
Assume that, under the flow, the smooth convex solution $\gamma(\cdot,t)$ is defined on $S^1\times[0,T_1]$ for some $T_1>0$ and its maximum anisotropic curvature $K_{\sigma}(t):=\max_{S^1}\kappa_{\sigma}(\cdot,t)$ is strictly increasing on $[0,T_1]$.
Set
\begin{equation*}
  c=-\frac{1}{K_\sigma(T_1)}<0,
\end{equation*}
and let $\widetilde\gamma_0$ be the curve determined by the support function
\begin{equation*}
  \widetilde h_0(\theta)=h_0(\theta)+c\sigma(\theta),
\end{equation*}
where $h_0$ denotes the support function of $\gamma_0$.
Then, under the flow \eqref{1.9} with initial data $\tilde{\gamma}_0$, $\tilde{\gamma}(\cdot,t)$ will remain smooth, convex $($with nonincreasing anisoperimetric ratio$)$, and enclosed by $\gamma(\cdot,t)$ for all $t\in[0,T_1)$, and will develop a singularity at time $T_1$, i.e., $\lim_{t\rightarrow T_1}\widetilde K_\sigma(t)=+\infty$.
\end{lemma}

\begin{proof}
Let $t\in[0,T_1)$, and let $h(\theta,t)$ and $\kappa_{\sigma}(\theta,t)$ be the support function and anisotropic curvature of $\gamma(\cdot,t)$, respectively, at the point of $\gamma(\cdot,t)$ with 	tangent angle $\theta\in S^1$.
Also let $\theta_1\in S^1$ be such that $\kappa_{\sigma}(\theta_1,T_1)=K_{\sigma}(T_1)$.
For each $t\in[0,T_1)$, consider the parallel curve $\tilde{\gamma}(\cdot,t)$ of $\gamma(\cdot,t)$ with its support function given by
$\tilde{h}(\theta,t)=h(\theta,t)+c\sigma$, $c<0$, $\theta\in S^1$.
By the  anisotropic curvature relation between $\widetilde\gamma(\cdot,t)$ and $\gamma(\cdot,t)$, which is
\begin{equation}\label{6.1}
    \frac{1}{\widetilde\kappa_{\sigma}(\theta,t)}
    =\frac{\widetilde h_{\theta\theta}+\widetilde h}{\varphi}
    =\frac{1}{\kappa_{\sigma}(\theta,t)}+c
    =\frac{1}{\kappa_{\sigma}(\theta,t)}-\frac{1}{K_{\sigma}(T_1)}.
\end{equation}
Since $\alpha=1$, the corresponding nonlocal term satisfies
$\widetilde\lambda(t)=\lambda(t)+c$, and hence
$\widetilde h_t=m(\widetilde\rho_{\sigma}-\widetilde\lambda(t))$.
Thus $\widetilde h$ satisfies the support-function equation of the ALP flow.

By \eqref{6.1} and $K_{\sigma}(t)<K_{\sigma}(T_1)$ for $t<T_1$, we know that $\widetilde\gamma(\cdot,t)$ is a smooth  convex solution on $[0,T_1)$, enclosed by $\gamma(\cdot,t)$ since $\widetilde h<h$.
At $\theta=\theta_1$, relation \eqref{6.1} gives $\widetilde\kappa_{\sigma}^{-1}(\theta_1,t)\to0$ as $t\rightarrow T_1$.
Therefore, $\widetilde\gamma(\cdot,t)$ develops a curvature singularity at time $T_1$.
\end{proof}

\begin{Example}
Let $\gamma_0(\theta)$ be a smooth, embedded, convex closed curve parametrized by the tangent angle $\theta$, and take $\alpha=1$, $\sigma(\theta)=\sqrt{1+3\cos^2\theta}$ and
$m(\theta)=1+\frac{1}{10}\sin2\theta$.
The support function of $\gamma_0$ is given by
\begin{equation*}
  h_0(\theta)=\sigma(\theta)
  \left(4+\frac{5}{4}X(\theta)-\frac{1}{15}Y(\theta)\right),
\end{equation*}
where
\begin{equation*}
  X(\theta)=\frac{5\cos^2\theta-1}{1+3\cos^2\theta},
  \qquad
  Y(\theta)=2X^2(\theta)-1.
\end{equation*}
Its radius of anisotropic curvature is
\begin{equation*}
  \rho_\sigma(\theta,0)
  =\frac{h_0(\theta)+h_0''(\theta)}{\varphi(\theta)}
  =\frac{159}{128}
  +2\left(X(\theta)-\frac{15}{16}\right)^2.
\end{equation*}
Then we obtain
\begin{equation*}
  K_{\sigma}(0)=\max_{\theta\in S^1}\kappa_{\sigma}(\theta,0)=\frac{128}{159}.
\end{equation*}
Let $\rho_0(\theta)=\rho_\sigma(\theta,0)$ and denote by $E$ the set of maximum points of $\kappa_{\sigma}(\cdot,0)$.
A direct calculation gives
\begin{equation*}
    E=\left\{\theta\in S^1:\cos^2\theta=\frac{31}{35}\right\},
    \quad
    \rho_0'=0,
    \quad
    \rho_0''=\frac{37975}{65536}<\frac{3}{5}
    \quad \text{on } E.
\end{equation*}
Since $h_0\geq \dfrac{161}{60}\sigma$ and $m+m''\geq \dfrac{7}{10}$, by \eqref{2.4} we obtain $\lambda(0)\geq\frac{161}{60}>\frac{159}{128}+1.$
From \eqref{2.6}, we obtain
\begin{equation*}
    \varphi\frac{\partial\rho_{\sigma}}{\partial t}(\theta,0)
    =m\rho_0''+(m+m'')(\rho_0-\lambda(0))
    <\frac{11}{10}\cdot\frac{3}{5}-\frac{7}{10}<0.
\end{equation*}
Therefore, $\partial_t\kappa_{\sigma}(\theta,0)>0$ for all $\theta\in E$.

By continuity and compactness, there exist a neighborhood $U$ of $E$ and $T_1>0$ such that
$\partial_t\kappa_{\sigma}>0$ on $U\times[0,T_1]$ and all maximum points of $\kappa_{\sigma}(\cdot,t)$ belong to $U$ for $t\in[0,T_1]$.
For any $0\leq t_0<t\leq T_1$, let $\theta_{t_0}$ be a maximum point of $\kappa_{\sigma}(\cdot,t_0)$.
Then
\begin{equation*}
    K_{\sigma}(t)\geq\kappa_{\sigma}(\theta_{t_0},t)
    >\kappa_{\sigma}(\theta_{t_0},t_0)=K_{\sigma}(t_0).
\end{equation*}
This shows that $K_{\sigma}(t)$ is strictly increasing on $[0,T_1]$.
Hence all the assumptions of Lemma 6.1 have now been verified.

We consider the initial curve $\widetilde\gamma_0$ defined by the support function
\begin{equation*}
  \begin{aligned}
\widetilde h_0(\theta)
&=
h_0(\theta)-\frac{\sigma(\theta)}{K_\sigma(T_1)}
\\
&=
\sigma(\theta)(4-K_{\sigma}^{-1}(T_1)+\frac{5}{4}X(\theta)-\frac{1}{15}Y(\theta)).
\end{aligned}
\end{equation*}
By \eqref{6.1}, the maximum anisotropic curvature of $\widetilde\gamma(\cdot,t)$ satisfies
\begin{equation*}
  \widetilde K_\sigma(t)=\frac{K_{\sigma}(t)K_{\sigma}(T_1)}{K_{\sigma}(T_1)-K_{\sigma}(t)},
\quad
t\in[0,T_1).
\end{equation*}
Since $K_\sigma(t)$ is continuous and strictly increasing on $[0,T_1]$, we obtain
\begin{equation*}
  \lim_{t\to T_1^-}\widetilde K_{\sigma}(t)=+\infty.
\end{equation*}
\end{Example}

\end{document}